\documentclass[11pt]{amsart}
\usepackage{amssymb,amsmath,mathtools,booktabs,array}
\usepackage{lmodern}
\usepackage[margin=1in]{geometry}
\usepackage{graphicx}
\usepackage{tikz}
\usetikzlibrary{arrows.meta,calc}
\usepackage[hidelinks]{hyperref}
\ifdefined\pdfglyphtounicode
  \input{glyphtounicode}
\fi

\newtheorem{theorem}{Theorem}[section]
\newtheorem{proposition}[theorem]{Proposition}
\newtheorem{lemma}[theorem]{Lemma}
\newtheorem{corollary}[theorem]{Corollary}
\newtheorem{mainthm}{Theorem}

\theoremstyle{definition}
\newtheorem{definition}[theorem]{Definition}
\newtheorem{remark}[theorem]{Remark}

\newcommand{\R}{\mathbb R}
\newcommand{\Z}{\mathbb Z}

\newcommand{\cS}{\mathcal S}

\newcommand{\so}{\mathfrak{so}}
\newcommand{\ind}{\operatorname{ind}}
\newcommand{\nul}{\operatorname{nul}}
\title[Morse index and spectral transitions of Angenent's tori]{Morse Index and Spectral Transitions of Angenent's Tori}
\author{Luan Figueiredo}
\thanks{Corresponding author: Luan Figueiredo, Universidade Federal de Juiz de Fora (UFJF), Juiz de Fora, MG, Brazil; \texttt{nogardnew@gmail.com}.}
\thanks{\textbf{Acknowledgments.} The author gratefully acknowledges Professor Ezequiel Barbosa (Universidade Federal de Minas Gerais, UFMG), under whose supervision this research has been developed since 2018.}
\date{December 20, 2026}
\subjclass[2020]{Primary 53E10; Secondary 58J50, 65G20}
\keywords{Self-shrinkers, Angenent tori, Morse index, nondegeneracy, spectral transition, computer-assisted proof}
\begin{document}
\raggedbottom

\begin{abstract}
We determine the Gaussian Morse index and nullity of Angenent's self-shrinking torus $\Sigma_A^n\subset\R^{n+1}$ in every integer dimension $n\ge2$. The index is $(n+1)(n+4)/2$ for $2\le n\le10$ and $(n+4)(n^2+2n+3)/6$ for $n\ge11$. The nullity is $n$, with kernel generated by ambient rotations. In particular, the torus is locally rigid modulo rotations at fixed center and scale. The change from quadratic to cubic index growth is explained by a unique degree-three spectral transition on the real-parameter family of profiles, at $10.97790<n_*<10.97794$. We combine the analytical angular reduction of the companion paper with two compact exact-arithmetic certificates for the integer index theorem. Separate computer-assisted estimates establish the continuous transition and large-dimensional spectral asymptotics.
\end{abstract}
\maketitle
\section{Introduction}

Angenent \cite{An} constructed embedded rotational self-shrinkers $\Sigma_A^n\simeq S^1\times S^{n-1}$ for integer $n\ge2$. We prove that their Gaussian index changes from quadratic to cubic growth at dimension eleven: the principal degree-three mode becomes unstable, adding the full multiplicity of the degree-three spherical harmonics. The degree-two contribution persists in every dimension, while degrees four and higher contribute no unstable modes.

For $n=2$, Zihan Hans Liu \cite{Liu} and Berchenko-Kogan \cite{BK3} proved index bounds. Berchenko-Kogan \cite{BK2} numerically found index $5$ after excluding translations and dilation. Palasek \cite[Appendix~A.2]{Palasek} reported full index $9$ and nullity $2$ numerically for his rotational torus. His certified results include nondegeneracy in the rotational, reflection-even class \cite[Remark~7.5]{Palasek} and a full spectral count for a different, nonrotational torus. Theorem~\ref{mi:thm:main} confirms the rotational counts for arbitrary normal variations.

The geometric background includes rotational classification \cite{KM}, variational existence \cite{DN}, immersed examples \cite{DK} and compactness and finiteness \cite{Mramor,MMM}. Duan \cite{Duan} treated rotational uniqueness for $n=2$ and Perdomo--Wei \cite{PW} for all integer $n\ge2$. Peng \cite{PengComp,Peng} developed profile comparisons and proved uniqueness under reflection symmetry, crediting the first proof in that class to an unpublished manuscript of Yile Liu.

This paper develops the index results of the combined preprint \cite{GSC}. The companion paper \cite{GSR} reduces the angular decomposition (see also \cite{BK3}) to a single eigenvalue $\Lambda_1(n)$. Two exact comparisons locate it between consecutive thresholds in integer dimensions. Continuing the profile equation to real $n$ explains why the transition occurs between ten and eleven. For nonintegral $n$ only the profile and its one-dimensional operators are considered.

\subsection*{Gaussian index and local rigidity}
A self-shrinker satisfies $H=\tfrac12\langle X,\nu\rangle$. For an oriented self-shrinker, with second fundamental form $A$ and unit normal $\nu$, put
\[
 \begin{gathered}
 d\gamma=e^{-|X|^2/4}\,d\mathrm{vol}_\Sigma,\qquad
 F(\Sigma)=(4\pi)^{-n/2}\int_\Sigma d\gamma,\\
 L=\Delta_\Sigma-\tfrac12\langle X,\nabla_\Sigma\cdot\rangle+|A|^2+\tfrac12.
 \end{gathered}
\]
The shrinker equation is the Euler--Lagrange equation of $F$ at fixed center and scale. For a normal variation of speed $v$,
\[
 \delta^2F_\Sigma(v,v)=-(4\pi)^{-n/2}\int_\Sigma vLv\,d\gamma,
 \qquad (\operatorname{ind}_F,\operatorname{nul}_F)
 =(\dim E_{>0}(L),\dim\ker L),
\]
where $E_{>0}(L)$ is the positive spectral subspace in $L^2(d\gamma)$ \cite{CM}. In particular, the index includes translations and dilations.
For a normal graph write $\Sigma_u=\{X(p)+u(p)\nu(p):p\in\Sigma\}$.
\begin{mainthm}[Index and nullity]\label{mi:thm:main}
Let $\Sigma_A^n$ be Angenent's torus in $\R^{n+1}$, $n\ge2$ integral. Then
\[
 \ind_F(\Sigma_A^n)=\begin{cases}
 (n+1)(n+4)/2,&2\le n\le10,\\[1mm]
 (n+4)(n^2+2n+3)/6,&n\ge11,
 \end{cases}
 \qquad \nul_F(\Sigma_A^n)=n.
\]
Moreover $\ker L=\{\langle JX,\nu\rangle:J\in\so(n+1)\}$.
\end{mainthm}

\begin{mainthm}[Local rigidity]\label{mi:thm:B}
Let $\Sigma=\Sigma_A^n$ and $0<\alpha<1$. There exists $\delta>0$ such that, for a normal graph $\Sigma_u$,
\[
 \|u\|_{C^{2,\alpha}}<\delta,\quad H_u=\tfrac12\langle X_u,\nu_u\rangle
 \quad\Longrightarrow\quad \Sigma_u=g\Sigma\quad(g\in SO(n+1)).
\]
\end{mainthm}

At $n=2$ the three translations and one dilation account for the difference $9-5=4$ between the two index conventions \cite{CM,BK2}.
\subsection*{The real-parameter profile and spectral transition}
For real $n\ge2$, set $m=n-1$ and $\mathbb H=\{(x,r):r>0\}$. For an arclength-parametrised curve $p=(x,r)$, our conventions are
\[
 T=p'=(\cos\theta,\sin\theta),\quad N=(-\sin\theta,\cos\theta),\qquad
 T'=\kappa N,\quad N'=-\kappa T.
\]
The weighted shrinking-profile equation is
\begin{equation}\label{eq:profile}
 x'=\cos\theta,\qquad r'=\sin\theta,\qquad
 \theta'=\kappa=\tfrac x2\sin\theta+D\cos\theta,\qquad D=\frac mr-\frac r2.
\end{equation}
\begin{definition}\label{def:S}
For real $n\ge2$, let $\cS_n$ consist of smooth simple closed curves in $\mathbb H$ with nowhere vanishing curvature, symmetric under $x\mapsto-x$, satisfying \eqref{eq:profile}. The curves are considered as unparametrised subsets. For integral $n$, identify each with its revolution about the centered $x$-axis, up to orthogonal transformations.
\end{definition}
On the right half-profile, take $s\in[0,b]$ from $(0,R)$ to $(0,l)$, with $b$ the half-profile arclength and $R=\max r$, $l=\min r$. Then $t=-\theta\in[0,\pi]$, $k=-\kappa>0$. Define
\[
 w=r^me^{-(x^2+r^2)/4},\quad \ell=\log w,\quad
 \mathcal A=\partial_s^2-\ell'\partial_s,\quad
 T_j=\mathcal A+1-a_j/r^2,\quad a_j=(j-1)(j+n-1).
\]
The Neumann ($v'(0)=v'(b)=0$) and Dirichlet ($v(0)=v(b)=0$) realizations of $T_j$ in $L^2(w^{-1}ds)$ have decreasing eigenvalues $\mu^{(i)}_{j,N}$ and $\mu^{(i)}_{j,D}$, respectively. See \cite[Sec.~2]{GSR} for the derivation of these operators from Gaussian stability for integral $n$; for $n=2$ the conjugated angular operator agrees with \cite[Theorem~3.7]{BK3}, after accounting for the opposite sign convention. For real $n$ the operators are defined by the displayed formulas.

\begin{theorem}[{Continuous-dimensional uniqueness; \cite[Thm.~A]{GSR}}]\label{main:profile}
For every real $n\ge2$, the class $\cS_n$ consists of exactly one profile. In the angle parametrisation,
its initial radius and its profile depend real-analytically on $n$ (locally also across the endpoint $n=2$).
\end{theorem}

For this unique profile, let $\Lambda_1(n)$ be the principal generalized Neumann eigenvalue of $(\mathcal A+1)v=\Lambda r^{-2}v$. Its Rayleigh characterization is
\begin{equation}\label{eq:lambda}
 \Lambda_1=\sup_{v\in H^1(0,b)\setminus\{0\}}\frac{\int_0^b w^{-1}(v^2-v'^2)\,ds}{\int_0^b r^{-2}w^{-1}v^2\,ds}\le R^2.
\end{equation}
The universal bound in \eqref{eq:lambda} follows from $r\le R$.
\begin{mainthm}[Unique continuous-dimensional transition]\label{mi:thm:transition}
On the unique real-parameter profiles of Thm.~\ref{main:profile}, let $\Lambda_1(n)$ be the principal generalized Neumann eigenvalue in \eqref{eq:lambda}. Set $\mathcal C(n)=\Lambda_1(n)-2(n+2)$. There exists a unique $n_*$ in $[2,\infty)$ at which $\mathcal C(n_*)=0$, and
\[
 10.97790<n_*<10.97794,\qquad \mathcal C'(n_*)>3/50.
\]
The function $\mathcal C$ is strictly negative for $2\le n<n_*$ and strictly positive for $n>n_*$. In fact $\mathcal C'(n)>3/50$ on $[10.9,11.1]$. The sign of $\mu^{(1)}_{3,N}(n)$ agrees with that of $\mathcal C(n)$, including at the zero.
\end{mainthm}

\begin{mainthm}[Critical asymptotics]\label{mi:thm:C}
On the unique real-parameter profiles of Thm.~\ref{main:profile}, set $\varepsilon=(2(n-1))^{-1/2}$. The second degree-two Neumann eigenvalue and the first degree-three Neumann eigenvalue are even analytic near $\varepsilon=0$ and satisfy
\[
 \mu^{(2)}_{2,N}=c_2\varepsilon^2+O(\varepsilon^4),\qquad
 \mu^{(1)}_{3,N}=c_3\varepsilon^2+O(\varepsilon^4),
\]
where $c_2<-2$ analytically and
\[
 -5.763726<c_2<-5.763724,\qquad 1.297325<c_3<1.307364.
\]
Moreover, for integer $n$,
\[
 \operatorname{sgn}\mu^{(1)}_{3,N}=\begin{cases}-1,&2\le n\le10,\\+1,&n\ge11,\end{cases}
 \qquad \lim_{n\to\infty}(n-1)\mu^{(1)}_{3,N}=c_3/2.
\]
\end{mainthm}

By Thm.~\ref{main:profile} and simple-eigenvalue perturbation theory, $\mathcal C$ is real analytic on $[2,\infty)$.

\paragraph{Guide to the proofs.}
The integer index and local rigidity theorems require only the analytical input from the companion paper and the two compact certificates in Appendix~\ref{mi:app:compact}; their proofs are in Sections~\ref{sec:input}--\ref{mi:sec:proofs}. The larger certificate suite is not needed for these theorems. It is used separately in Section~\ref{mi:sec:transition} to locate the continuous crossing and in Section~\ref{mi:sec:limit} to establish the asymptotics. Appendix~\ref{app:reproduction} gives the precise verification dependencies.

\section{Input from the companion paper}\label{sec:input}
We use the following analytical results of \cite{GSR}, in the notation of the introduction. The separated Jacobi operators are
\[
 L_j=\partial_s^2+\ell'\partial_s+V_j,\qquad V_j=\kappa^2+\frac{m\cos^2\theta}{r^2}+\frac12-\frac{j(j+n-2)}{r^2},\qquad wL_jw^{-1}=T_j,
\]
where $L_j$ acts in $L^2(w\,ds)$. We write $L_{j,N}$ for its Neumann realization.
\begin{theorem}[{\cite[Theorem~B]{GSR}}]\label{main:gap}
For every real $n\ge2$, $\mu_{0,N}^{(1)}>1=\mu_{0,N}^{(2)}>0>\mu_{0,N}^{(3)}$. In particular $L_{0,N}$ is invertible.
\end{theorem}
\begin{theorem}[{Universal angular reduction; \cite[Thm.~C]{GSR}}]\label{thm:reduction}
Let $n\ge2$ be integral and let $\Sigma$ be generated by a profile in $\cS_n$. Let $\Lambda_1$ be the largest Neumann eigenvalue of $(\mathcal A+1)v=\Lambda r^{-2}v$, and set $a_j=(j-1)(j+n-1)$, $d_j=\binom{n+j-1}{j}-\binom{n+j-3}{j-2}$ for $j\ge2$. Then
\[
 \operatorname{ind}_F\Sigma=3+2n+\sum_{\substack{j\ge2\\a_j<\Lambda_1}}d_j,\qquad
 \operatorname{nul}_F\Sigma=n+\sum_{\substack{j\ge2\\a_j=\Lambda_1}}d_j.
\]
Here $d_j$ is the multiplicity of the degree-$j$ spherical harmonics. In particular, if no threshold equals $\Lambda_1$, the kernel consists precisely of the normal components of ambient rotations.
\end{theorem}

\begin{lemma}[{\cite[Lemma~4.8 and Lemma~A.1]{GSR}}]\label{lem:protected}
The first two Neumann modes of $\mathcal A$ are $1$ and $B_0=w\cos t$ with eigenvalues $0$ and $-1/2$. Moreover $B_0'=-xw/2$ and $T_0(wH)=wH$ for $2H=r\cos t+x\sin t$.
\end{lemma}
\begin{proposition}[{Radial moment; \cite[Prop.~4.11]{GSR}}]\label{prop:moment}
On the half-profile we have
\[
 \frac{\int wr^2\cos^2t\,ds}{\int w\cos^2t\,ds}
 =2m+2\frac{\int wx^2\sin^2t\,ds}{\int wx^2\,ds}<2n.
\]
\end{proposition}
\begin{proposition}[{Third Neumann level; \cite[Prop.~4.13]{GSR}}]\label{prop:third-gap}
Let $0<\gamma_1<\gamma_2<\cdots$ be the nonzero Neumann eigenvalues of $-\mathcal A$ on a profile in $\cS_n$, $n\ge2$ real, and put $d_0=m/R^2$. Then $\gamma_1=1/2$ and, for every $0<\alpha\le1$,
\[
 \gamma_2\ge 1+\frac\alpha2+\min\left\{d_0,\ \frac{(2-\alpha(\alpha+1))(1+d_0)}{2}\right\}.
\]
In particular $\gamma_2>3/2$.
\end{proposition}

\section{Scalar spectral comparisons}\label{mi:sec:scalar}
By Theorem~\ref{thm:reduction}, the remaining thresholds are $a_2=n+1<a_3=2(n+2)<a_4=3(n+3)$. The integer-dimensional classification requires
\begin{equation}\label{mi:eq:targets}
 \begin{cases}
 a_2<\Lambda_1<a_3,&2\le n\le10,\\
 a_3<\Lambda_1<a_4,&n\ge11.
 \end{cases}
\end{equation}
For $2\le n\le10$ the radial trial gives the lower bound and projection onto two modes gives the upper bound. For $n\ge11$ a single cubic trial and a radius estimate suffice. Both arguments use the same angle parametrisation.
\subsection{Support coordinates}\label{mi:sec:finite}
Choose a positive rational center $c$ and set
\[
 x=h\sin t+h_t\cos t,\quad r=c+h\cos t-h_t\sin t,\quad U=h+h_{tt}.
\]
An even periodic support function $h$ satisfies $x_t=U\cos t$, $r_t=-U\sin t$. The profile equation, for $U,r>0$, is equivalent to
\begin{equation}\label{mi:eq:finiteR}
 UK-2r/c=0,\qquad K=(xr\sin t+(r^2-2m)\cos t)/c.
\end{equation}
Conversely,
\[
 U,r>0,\quad \eqref{mi:eq:finiteR}\quad\Longrightarrow\quad
 k=1/U>0,\quad x(0)=x(\pi)=0,\quad r_t<0,\quad x>0\quad(0<t<\pi).
\]
Indeed $x_t\gtrless0$ on the two sides of $\pi/2$. Reflection yields a smooth strictly convex embedded closed profile; uniqueness follows from Thm.~\ref{main:profile}.
\subsection{Two protected modes}\label{mi:sec:modes}
Write $[F]=\pi^{-1}\int_0^\pi F\,dt$, $U=ds/dt$, $S=\sin t$, $C=\cos t$, so that $w^{-1}ds=Uw^{-1}dt$.

\begin{lemma}[Radial trial]\label{mi:lem:radial-trial}
If $[(U/w)\,r^2(r^2-a-4S^2)]>0$, then $\Lambda_1>a$.
\end{lemma}
\begin{proof}
Take $v=r^2$ in \eqref{eq:lambda}; $v'=-2rS$. The numerator minus $a$ times the denominator is $\pi[(U/w)r^2(r^2-4S^2-a)]$.
\end{proof}

\begin{lemma}[Two protected modes]\label{mi:lem:two-modes}
Let $a>0$, $0<d\le\gamma_2-1$ with $\gamma_2$ as in Prop.~\ref{prop:third-gap}, $F=r^2/(a+dr^2)$, and
\[
 M=[U/w],\quad N=[UwC^2],\quad E_0=[(U/w)F],\quad E_1=[UCF],\quad E_2=[UwC^2F].
\]
Put $s_0=M-(1+d)E_0$ and $s_1=N-(\tfrac12+d)E_2$. If $s_0>0$, $s_1>0$ and
\[
 \Delta=s_0s_1-(1+d)(\tfrac12+d)E_1^2>0,
\]
then $\Lambda_1<a$.
\end{lemma}
\begin{proof}
Use $L^2(w^{-1}ds/\pi)$, in which $b_0=M^{-1/2}$ and $b_1=B_0/\sqrt N$ are orthonormal eigenfunctions of $-\mathcal A$ with eigenvalues $0$ and $1/2$. Expanding $v$ in eigenfunctions and using $\gamma_j\ge\gamma_2\ge1+d$ for $j\ge2$,
\[
 \langle(\mathcal A+1-a/r^2)v,v\rangle
 \le(1+d)\langle v,b_0\rangle^2+(\tfrac12+d)\langle v,b_1\rangle^2-\int(d+a/r^2)v^2\,\frac{w^{-1}ds}\pi .
\]
Put $z=(d+a/r^2)^{1/2}v$, so that $(d+a/r^2)^{-1}=F$. The first two terms sum to $\|Bz\|^2$, where $Bz$ collects the inner products of $z$ with $\sqrt{1+d}\,b_0\sqrt F$ and $\sqrt{1/2+d}\,b_1\sqrt F$, and their Gram matrix $G=BB^*$ is
\[
 G=\begin{pmatrix}(1+d)E_0/M&\kappa E_1\\ \kappa E_1&(1/2+d)E_2/N\end{pmatrix},\qquad \kappa=\sqrt{\frac{(1+d)(1/2+d)}{MN}}.
\]
The hypotheses give $I-G>0$, so $\|B\|^2=\|BB^*\|<1$. Hence, for some $\eta>0$, the form is at most
\[
 -\eta\int(d+a/r^2)v^2\,\frac{w^{-1}ds}\pi\le-\eta a\int r^{-2}v^2\,\frac{w^{-1}ds}\pi,
\]
and \eqref{eq:lambda} gives $\Lambda_1\le(1-\eta)a$.
\end{proof}

\begin{remark}\label{mi:rem:s1}
Prop.~\ref{prop:moment} gives $[Uwr^2C^2]<2nN$. Since $z\mapsto z/(a+dz)$ is increasing and concave, Jensen's inequality for the probability density $UwC^2/(\pi N)$ gives $E_2/N\le2n/(a+2nd)$. For $a=a_3$ this yields $s_1\ge N(n+4)/(2(n+2+nd))>0$ analytically, so only the signs of $s_0$ and $\Delta$ require computation.
\end{remark}

\subsection{The lower integer dimensions}\label{mi:sec:lower}
\begin{proposition}[Compact certificate, $2\le n\le10$]\label{mi:prop:lower}
For each integer $2\le n\le10$ the data of App.~\ref{mi:app:lower} certify the unique profile in a coefficient ball and the bounds below, with $a=a_3$ and the displayed $d$:
\[
\begin{array}{c|rrrrr}
 n&d&[(U/w)r^2(r^2-a_2-4S^2)]>&s_0>&s_1>&\Delta>\\\hline
2&.516014&49&.5693&.1384&.02492\\
3&.569120&77&.5232&.1242&.01730\\
4&.603234&117&.4533&.1134&.01041\\
5&.627901&167&.3947&.1054&.00628\\
6&.646969&225&.3478&.0993&.00378\\
7&.662360&292&.3101&.0945&.00221\\
8&.675167&367&.2794&.0907&.00118\\
9&.686067&451&.2540&.0875&.00050\\
10&.695509&544&.2327&.0849&.0000385
\end{array}
\]
Here $[\cdot]$ uses a constant rescaling of $w$, which does not affect any sign. Consequently $a_2<\Lambda_1<a_3$ for $2\le n\le10$.
\end{proposition}
\begin{proof}
For each row, $d$ is the bound of Prop.~\ref{prop:third-gap} with $\alpha=17/20$ and $d_0$ replaced by $m/\bar R^2$, rounded down to six decimals, where $\bar R\ge R$ is the certified upper radius; the bound is increasing in $d_0$, so $d\le\gamma_2-1$. App.~\ref{mi:app:lower} encloses the profile and all six means as coefficient balls. The lower sign follows from Lem.~\ref{mi:lem:radial-trial} with $a=a_2$, and the upper sign from Lem.~\ref{mi:lem:two-modes} with $a=a_3$, using the interval lower bounds of $s_0,s_1,\Delta$.
\end{proof}

\subsection{A uniform cubic Rayleigh certificate}\label{mi:sec:cubic}
\subsubsection{Rescaled profile equations}
Put $\varepsilon=(2(n-1))^{-1/2}$, $r=\varepsilon^{-1}+y$, $t=-\theta$, and
\[
  D=\frac{n-1}{r}-\frac r2=-\frac{y(2+\varepsilon y)}{2(1+\varepsilon y)},\qquad
  k=\frac{x\sin t}{2}-D\cos t .
\]
The profile equations become
\begin{equation}\label{mi:eq:rescaled}
  x_t=\frac{\cos t}{k},\qquad y_t=-\frac{\sin t}{k},\qquad x(0)=0,\ y(0)=a,
\end{equation}
with top radius $R=\varepsilon^{-1}+a$, and the closure condition is $g(\varepsilon,a):=x(\pi)=0$. The system is analytic on $\{k>0,\ 1+\varepsilon y>0\}$, including $\varepsilon=0$; the standard local dependence theory for ODEs is discussed in \cite{CL}. For $\varepsilon>0$, $n=1+(2\varepsilon^2)^{-1}$; Thm.~\ref{main:profile} is used only for $n\ge2$.

The weight, normalised by an $\varepsilon$-dependent constant, is
\begin{equation}\label{mi:eq:wexp}
  \log w_\varepsilon=-\frac{x^2}4-\frac{y^2}4+\frac{\log(1+\varepsilon y)-\varepsilon y}{2\varepsilon^2}
  =-\frac{x^2}4-\frac{y^2}2+\frac{\varepsilon y^3}6+O(\varepsilon^2),
\end{equation}
analytic in $\varepsilon$; constant factors do not affect $T_j$ or the eigenvalues. In these variables
\[
  P_j=1-\frac{(j-1)/2+\varepsilon^2j(j-1)}{(1+\varepsilon y)^2},\qquad
  \ell'=-\frac{x\cos t}{2}-D\sin t .
\]

Put $h=x\sin t+y\cos t$. Then
\[
 x=h\sin t+h_t\cos t,\quad y=h\cos t-h_t\sin t,\quad U=h+h_{tt}=k^{-1}.
\]
With $K=2(1+\varepsilon y)k$, equation \eqref{mi:eq:rescaled} becomes
\begin{equation}\label{mi:eq:globalR}
 K=K_1h+\varepsilon yh,\quad K_1h=h(1+\cos^2t)-h_t\sin t\cos t,
 \qquad R=UK-2(1+\varepsilon y)=0.
\end{equation}
Conversely, for an even $2\pi$-periodic $h$,
\[
 R=0,\quad K>0,\quad 1+\varepsilon y>0
 \ \Longrightarrow\ U=2(1+\varepsilon y)/K>0,
 \quad (x_t,y_t)=U(\cos t,-\sin t).
\]
As before, $x(0)=x(\pi)=0$ and $x>0$ inside; reflection yields a smooth strictly convex embedded curve, with $r>0$ for $\varepsilon>0$.

In \eqref{mi:eq:globalR}, $R$ denotes the residual only within that equation and its contraction argument. Elsewhere $R$ is the outer radius. For the cubic trial we use the scale $\sigma$ below, write $B=w_\varepsilon\cos t$ and suppress the weight subscript.
\[
 \sigma=\frac{161}{720},\qquad p=\frac\varepsilon\sigma,\qquad
 P_3=1-\frac{a_3}{r^2}=\varepsilon\widetilde P,\quad \widetilde P=\frac{2y+\varepsilon(y^2-6)}{(1+\varepsilon y)^2}.
\]
For $l\ge2$, the protected equation $\mathcal AB=-B/2$ and Neumann integration by parts give
\begin{equation}\label{mi:eq:Bpowers}
 \int B^{l-2}B'^2\,w^{-1}ds=\frac1{2(l-1)}\int B^l\,w^{-1}ds .
\end{equation}
Let $Z_l=Uw^{l-1}\cos^lt$ and consider the trial function $v=1+\varepsilon(b_1B+b_2B^2+b_3B^3)$, with $q=p^2$ and
\[
\begin{aligned}
 b_1&=12.7087-4.5876q+1.1550q^2,\qquad b_3=2.0402+1.1756q-1.6375q^2,\\
 b_2&=\varepsilon(36.9216-31.2113q+10.2667q^2).
\end{aligned}
\]
It is not identically zero since $v=1$ at $t=\pi/2$. By \eqref{mi:eq:Bpowers}, the Rayleigh numerator $N_3=\pi^{-1}\int(P_3v^2-v'^2)w^{-1}ds$ satisfies
\begin{equation}\label{mi:eq:cubicH}
 H(p):=\frac{N_3}{\varepsilon^2}
 =\frac{[\widetilde PZ_0]}{\varepsilon}+2\sum_{i=1}^3b_i[\widetilde PZ_i]
 +\sum_{i,j=1}^3b_ib_j\Bigl(\varepsilon[\widetilde PZ_{i+j}]-\frac{ij}{2(i+j-1)}[Z_{i+j}]\Bigr).
\end{equation}
The first mean is odd in $p$ by reflection parity, so $H$ is even and analytic at $p=0$.

\begin{proposition}[Uniform cubic certificate]\label{mi:prop:cubic}
For every real $n\ge1+1/(2\sigma^2)$, in particular for every integer $n\ge11$, the profile satisfies $R<\sqrt{2(n-1)}+2$ and
\[
 a_3<\Lambda_1<a_4 .
\]
\end{proposition}
\begin{proof}
App.~\ref{mi:app:cubic} certifies a solution of \eqref{mi:eq:globalR} for $0\le p\le1$ with $U>0$ and $|\varepsilon y|<1$, identified with the profile of Thm.~\ref{main:profile}, and a coefficient ball for $H$ whose Bernstein coefficients on $q\in[0,1]$ give $H>23/10000$. Thus $N_3>0$ and \eqref{eq:lambda} gives $\Lambda_1>a_3$. The same enclosure gives $R<\sqrt{2m}+2$ at $t=0$. With $s=\sqrt{2m}$, $a_4-(s+2)^2=\tfrac12(s-4)^2>0$ for $s>4$, and $\Lambda_1\le R^2<a_4$.
\end{proof}

The supplementary note \emph{A geometric radius bound for Angenent profiles} gives an independent proof of the radius estimate for $n\ge11$ using the meridian energy and turning identities.

\section{Index, nullity and local rigidity}\label{mi:sec:proofs}
\begin{proof}[Proof of Thm.~\ref{mi:thm:main}]
Propositions~\ref{mi:prop:lower} and \ref{mi:prop:cubic} give \eqref{mi:eq:targets}. Since $a_j$ increases strictly for $j\ge2$, degree two contributes in every dimension and degree three contributes precisely for $n\ge11$. No threshold equals $\Lambda_1$.
Thm.~\ref{thm:reduction} therefore yields
\begin{align*}
 \ind_F&=3+2n+d_2+\mathbf1_{\{n\ge11\}}d_3,\\
 d_2&=\tfrac12n(n+1)-1,\qquad d_3=\tfrac16 n(n-1)(n+4),\\
 \nul_F&=n,\qquad \ker L=\{\langle JX,\nu\rangle:J\in\so(n+1)\}.
\end{align*}
Substitution yields Thm.~\ref{mi:thm:main}.
\end{proof}

\begin{proof}[Proof of Theorem~\ref{mi:thm:B}]
Let $K=\ker L$, let $P$ be Gaussian orthogonal projection onto $K$, and put $P^\perp=I-P$. On small normal graphs $X_u=X+u\nu$ the pulled-back shrinker equation is the smooth map
\[
 \mathcal S(u)=H_u-\tfrac12\langle X_u,\nu_u\rangle,\qquad
 \mathcal S:C^{2,\alpha}\longrightarrow C^{0,\alpha},\qquad D\mathcal S(0)=-L
\]
by the first variation formulas \cite[\S4]{CM}. Self-adjointness, the Fredholm alternative and Schauder estimates \cite[Ch.~6]{GT} make $L:C^{2,\alpha}\cap K^\perp\to C^{0,\alpha}\cap K^\perp$ an isomorphism. The implicit function theorem therefore gives a unique small $h=\eta(k)\in K^\perp$ solving $P^\perp\mathcal S(k+h)=0$ for each small $k\in K$.

Every such kernel coordinate is realized by a rotation. Indeed, let $\mathfrak m$ complement the Lie algebra of rotations fixing the axis in $\so(n+1)$. For small $\xi\in\mathfrak m$ the rotated surface is a graph $v_\xi$ depending smoothly on $\xi$, by applying the implicit function theorem to the signed distance equation
$d_\Sigma(e^{-\xi}(X+v_\xi\nu))=0$.
The differential of $\xi\mapsto Pv_\xi$ at zero is $\xi\mapsto\langle\xi X,\nu\rangle$, an isomorphism onto $K$ by Theorem~\ref{mi:thm:main} and $\dim\mathfrak m=n$. Given a small solution $u$, choose $\xi$ with $Pv_\xi=Pu$. Both graphs solve the projected equation, so uniqueness gives $u=Pu+\eta(Pu)=v_\xi$.
\end{proof}

\begin{corollary}\label{mi:cor:B}
Let $n\ge2$ and $\rho>\max_\Sigma|X|+1$. There is $\delta>0$ such that every connected properly
embedded self-shrinker $\Sigma'$ for which $\Sigma'\cap B_\rho$ is the normal graph over $\Sigma$ of a
function with $C^{2,\alpha}$-norm $<\delta$ is a rotation of $\Sigma$. In particular, connected properly
embedded shrinkers converging to $\Sigma$ smoothly on compact sets with multiplicity one are eventually
rotations of $\Sigma$.
\end{corollary}

\begin{proof}
For sufficiently small $\delta$ the graph $G=\Sigma'\cap B_\rho$ lies in $B_{\rho-1/2}$. Thus $G$ is nonempty, open in $\Sigma'$ and compact, hence closed. Connectedness gives $\Sigma'=G$; apply Thm.~\ref{mi:thm:B}. Smooth local convergence with multiplicity one supplies these graph hypotheses for large indices.
\end{proof}

\section{The real-parameter spectral transition}\label{mi:sec:transition}
\subsection{The large-dimensional branch}\label{mi:sec:bridge}
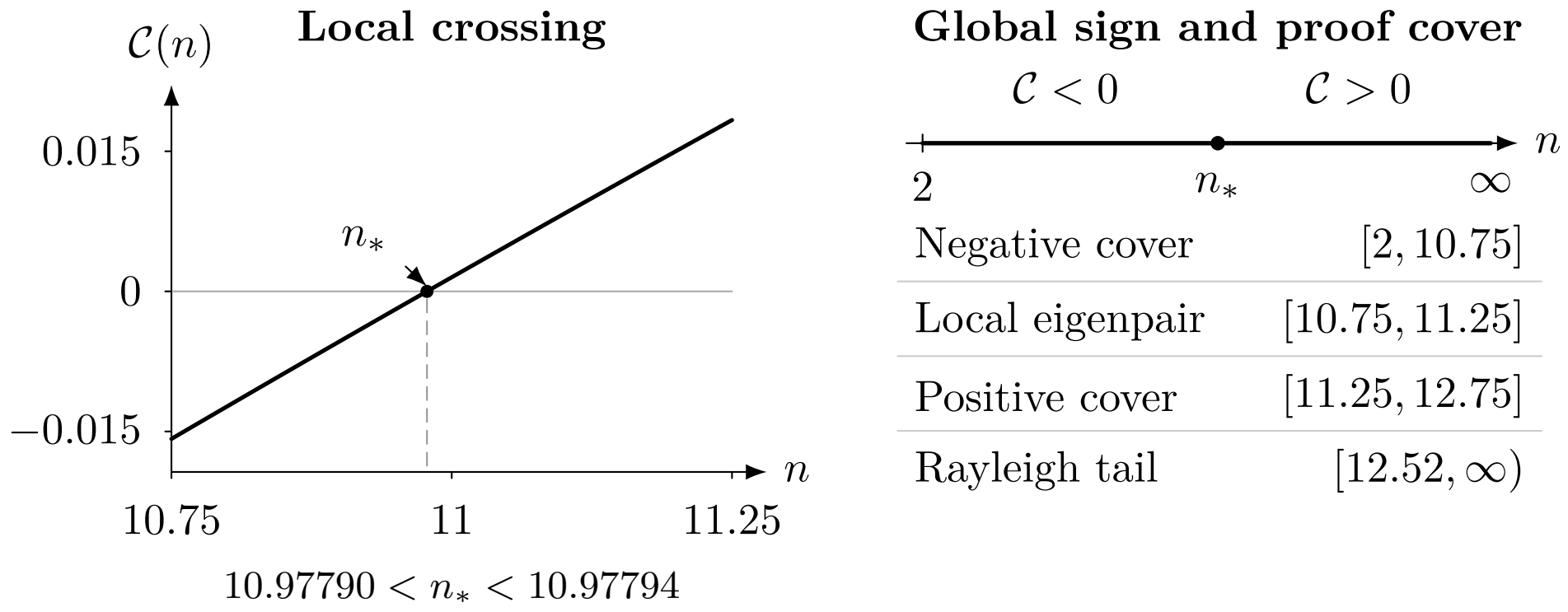
\begin{figure}[htbp]
\centering
\begin{tikzpicture}[x=1cm,y=1cm,>=Latex,font=\small,line cap=round,line join=round]
  \node[font=\small\bfseries] at (3.1,4.60) {Local crossing};
  \draw[->] (.85,1.05) -- (.85,4.16) node[above] {$\mathcal C(n)$};
  \draw[->] (.85,1.05) -- (5.63,1.05) node[right] {$n$};
  \draw[gray!65,thin] (.85,2.5) -- (5.35,2.5);
  \foreach \y/\lab in {1.375/{-0.015},2.5/{0},3.625/{0.015}}
    {\draw (.80,\y) -- (.85,\y) node[left=3pt] {$\lab$};}
  \foreach \x/\lab in {.85/{10.75},3.10/{11},5.35/{11.25}}
    {\draw (\x,1.00) -- (\x,1.05) node[below=4pt] {$\lab$};}
  \draw[black,line width=.95pt] plot coordinates {(0.850000,1.315469) (0.895000,1.341778) (0.940000,1.368072) (0.985000,1.394351) (1.030000,1.420616) (1.075000,1.446866) (1.120000,1.473102) (1.165000,1.499323) (1.210000,1.525529) (1.255000,1.551721) (1.300000,1.577898) (1.345000,1.604060) (1.390000,1.630208) (1.435000,1.656342) (1.480000,1.682460) (1.525000,1.708565) (1.570000,1.734655) (1.615000,1.760730) (1.660000,1.786791) (1.705000,1.812837) (1.750000,1.838869) (1.795000,1.864887) (1.840000,1.890890) (1.885000,1.916879) (1.930000,1.942853) (1.975000,1.968813) (2.020000,1.994759) (2.065000,2.020690) (2.110000,2.046606) (2.155000,2.072509) (2.200000,2.098397) (2.245000,2.124271) (2.290000,2.150130) (2.335000,2.175976) (2.380000,2.201806) (2.425000,2.227623) (2.470000,2.253426) (2.515000,2.279214) (2.560000,2.304988) (2.605000,2.330747) (2.650000,2.356493) (2.695000,2.382224) (2.740000,2.407941) (2.785000,2.433644) (2.830000,2.459333) (2.875000,2.485007) (2.920000,2.510668) (2.965000,2.536314) (3.010000,2.561946) (3.055000,2.587565) (3.100000,2.613169) (3.145000,2.638759) (3.190000,2.664335) (3.235000,2.689896) (3.280000,2.715444) (3.325000,2.740978) (3.370000,2.766498) (3.415000,2.792003) (3.460000,2.817495) (3.505000,2.842973) (3.550000,2.868437) (3.595000,2.893887) (3.640000,2.919323) (3.685000,2.944744) (3.730000,2.970153) (3.775000,2.995547) (3.820000,3.020927) (3.865000,3.046293) (3.910000,3.071646) (3.955000,3.096984) (4.000000,3.122309) (4.045000,3.147620) (4.090000,3.172917) (4.135000,3.198200) (4.180000,3.223470) (4.225000,3.248725) (4.270000,3.273967) (4.315000,3.299195) (4.360000,3.324410) (4.405000,3.349610) (4.450000,3.374797) (4.495000,3.399970) (4.540000,3.425130) (4.585000,3.450275) (4.630000,3.475407) (4.675000,3.500526) (4.720000,3.525630) (4.765000,3.550721) (4.810000,3.575799) (4.855000,3.600862) (4.900000,3.625912) (4.945000,3.650949) (4.990000,3.675972) (5.035000,3.700981) (5.080000,3.725977) (5.125000,3.750959) (5.170000,3.775928) (5.215000,3.800883) (5.260000,3.825824) (5.305000,3.850752) (5.350000,3.875667)};
  \draw[gray!80,densely dashed] (2.90128,1.10) -- (2.90128,2.50);
  \fill (2.90128,2.50) circle (1.5pt);
  \node[anchor=south east] at (2.72,2.68) {$n_*$};
  \draw[thin,->] (2.73,2.70) -- (2.90128,2.54);
  \node[anchor=north,font=\footnotesize] at (3.10,.37) {$10.97790<n_*<10.97794$};
  \begin{scope}[shift={(6.60,0)}]
    \node[font=\small\bfseries] at (2.65,4.60) {Global sign and proof cover};
    \draw[->] (.15,3.69) -- (5.06,3.69) node[right] {$n$};
    \draw[line width=1pt] (.28,3.69) -- (2.65,3.69);
    \draw[line width=1pt] (2.65,3.69) -- (4.84,3.69);
    \fill (2.65,3.69) circle (1.65pt);
    \draw (.28,3.62)--(.28,3.76);
    \node[below=3pt] at (.28,3.69) {$2$};
    \node[below=3pt] at (2.65,3.69) {$n_*$};
    \node[below=3pt] at (4.84,3.69) {$\infty$};
    \node[above=5pt] at (1.43,3.69) {$\mathcal C<0$};
    \node[above=5pt] at (3.78,3.69) {$\mathcal C>0$};
    \node[anchor=west] at (.08,2.86) {Negative cover};
    \node[anchor=east] at (5.25,2.86) {$[2,10.75]$};
    \draw[gray!40,thin] (.08,2.58)--(5.25,2.58);
    \node[anchor=west] at (.08,2.26) {Local eigenpair};
    \node[anchor=east] at (5.25,2.26) {$[10.75,11.25]$};
    \draw[gray!40,thin] (.08,1.98)--(5.25,1.98);
    \node[anchor=west] at (.08,1.66) {Positive cover};
    \node[anchor=east] at (5.25,1.66) {$[11.25,12.75]$};
    \draw[gray!40,thin] (.08,1.38)--(5.25,1.38);
    \node[anchor=west] at (.08,1.06) {Rayleigh tail};
    \node[anchor=east] at (5.25,1.06) {$[12.52,\infty)$};
  \end{scope}
\end{tikzpicture}
\caption{The degree-three spectral transition. Left: sampled values of the local Fourier--Taylor candidate for $\mathcal C(n)=\Lambda_1(n)-2(n+2)$, which has uniform error at most $10^{-6}$ on the local window. The segments join the samples. The marked zero is displayed at the midpoint of its certified enclosure. Right: the proved global signs and the exact parameter intervals used in the proof (sign axis not to scale). No global monotonicity is asserted.}
\label{mi:fig:transition}
\end{figure}

The crossing proof combines a sign cover away from eleven, a local eigenpair near eleven, and a positive tail extending to infinity (Fig.~\ref{mi:fig:transition}). We first construct the branch at $\varepsilon=0$ used for the positive tail and for Theorem~\ref{mi:thm:C}. In \eqref{mi:eq:globalR} now set $p=10\varepsilon$.
\begin{proposition}[Global profile]\label{mi:prop:global-profile}
There is a family solving \eqref{mi:eq:globalR} on $|p|\le1$, analytic in $p$ for $|p|<1$ and continuous
up to the endpoints, satisfying $h(-p,\pi-t)=h(p,t)$ and
\begin{equation}\label{mi:eq:globalG}
 |y|<3/2,\qquad k>0,\qquad x>0\quad(0<t<\pi).
\end{equation}
At $\varepsilon=0$ its initial offset differs from $1.365600718811$ by less than $2\cdot10^{-9}$. For $0<\varepsilon\le1/10$, it is the profile of Thm.~\ref{main:profile}.
\end{proposition}
\begin{proof}
Use the real even-in-$t$ coefficient algebra
\[
 \mathcal B_1=\left\{f=\sum_{i\ge0,j\in\Z}f_{ij}p^ie^{ijt}:\|f\|=\sum_{i,j}|f_{ij}|<\infty\right\}_{\mathrm{real,even}},
 \qquad \|fg\|\le\|f\|\|g\|.
\]
The cosine coefficient norm equals the Laurent norm. With $J=(1-\partial_t^2)^{-1}$, $z=J^{-1}h$, $Yh=y$ and $U=(2J-I)z$,
\[
 \|J\|,\ \|YJ\|,\ \|2J-I\|\le1,\qquad \|K_1J\|\le2.
\]
These Fourier-column bounds make $R(z)$ a bounded polynomial map.
The dyadic arrays in \texttt{anc/global/coefficients.json} specify $\bar z$ (via $\bar h$), a multiplier $Q$,
and an operator $\mathcal B$ on cosine modes $0,\ldots,28$, identity on the remaining modes.
Define $F=-QR$, $\mathcal N(z)=z-\mathcal BF(z)$. App.~\ref{mi:app:global} verifies
\[
 \|R(\bar z)\|<4.6\cdot10^{-11},\quad
 \|I-\mathcal BDF(\bar z)\|<0.257,\quad
 \|\mathcal BF(\bar z)\|<2.1\cdot10^{-10}.
\]
On $\|z-\bar z\|\le\rho=10^{-9}$, $\mathrm{Lip}(\mathcal BDF)\le23$. Thus
\[
 0.257+23\rho<1,\qquad 2.1\cdot10^{-10}+0.257\rho+23\rho^2/2<\rho.
\]
Banach's theorem gives a unique fixed point. The defect bound implies $\mathcal BDF(\bar z)$ is invertible, so $\mathcal B$ is surjective and its square finite block invertible. Also $\|QK(\bar z)-1\|<1\Rightarrow Q$ invertible. Hence
\[
 \mathcal N(z)=z\Longrightarrow\mathcal BF(z)=0\Longrightarrow R(z)=0.
\]
App.~\ref{mi:app:global} gives $K\ne0$, $1+\varepsilon y>0$ and $K(0,0)>0$, hence $K>0$ on the real rectangle. Since $h=Jz\in C^2$ in $t$, the ODE gives smoothness. Invariance of the equation and ball, together with uniqueness of the zero, gives $h(-p,\pi-t)=h(p,t)$ without assuming equivariance of $\mathcal B$.
From the equation $U=2(1+\varepsilon y)/K>0$, so $y_t=-U\sin t<0$ on the open half and $x>0$ there.
The maximum of $|y|$ occurs at a tip, where $y=\pm h$. The bound $\|\bar h\|+\rho<3/2$ therefore gives \eqref{mi:eq:globalG}.
Evaluation of $h(0,0)$ gives the offset. Thm.~\ref{main:profile} identifies the branch for $0<\varepsilon\le1/10$.
\end{proof}

\subsubsection{One Rayleigh moment}
Let $B=w\cos t$ and $dW=U w^{-1}dt$. The protected identities $\mathcal A1=0$, $\mathcal A B=-B/2$, $B'=-xw/2$ follow from the profile equations (see Lem.~\ref{lem:protected}). For the degree-three operator choose $v=1+12\varepsilon B$. With $[f]=\pi^{-1}\int_0^\pi f\,dt$, set
\[
 S=Uw\cos^2t,\qquad V=U/w,\qquad Z=U\cos t,
 \qquad \widetilde p=\frac{2y+\varepsilon(y^2-6)}{(1+\varepsilon y)^2}.
\]
Then $P_3=\varepsilon\widetilde p$ and the Rayleigh numerator divided by $\pi$ is
\begin{align*}
 N_3={}&[P_3V+24\varepsilon P_3Z+144\varepsilon^2P_3S-72\varepsilon^2 S],\\
 N_3/\varepsilon^2={}&[\widetilde p V]/\varepsilon+24[\widetilde p Z]+144\varepsilon[\widetilde p S]-72[S].
\end{align*}
The mean $[\widetilde p V]$ is odd in $p=10\varepsilon$ by exact reflection parity. Dividing by $\varepsilon$ is a shift of power-series coefficients, not division of an interval containing zero.
\begin{proposition}[Uniform large-dimensional thresholds]\label{mi:prop:large}
For every real $n\ge51$, the generalized eigenvalue on the unique profile satisfies $a_3<\Lambda_1<a_4$.
\end{proposition}
\begin{proof}
By App.~\ref{mi:app:global},
\[
 1.76<N_3/\varepsilon^2<3.56
 \quad\Longrightarrow\quad \mu^{(1)}_{3,N}>0\quad\Longleftrightarrow\quad\Lambda_1>a_3.
\]
With $z=\sqrt{2(n-1)}$, Prop.~\ref{mi:prop:global-profile} gives
\[
 R<z+2,\qquad a_4-(z+2)^2=\tfrac12(z-4)^2\ge0
 \quad\Longrightarrow\quad \Lambda_1\le R^2<a_4.
\]
In particular, $\Lambda_1>a_3>a_2$.
\end{proof}

The transition data are in \texttt{anc/transition/}. Appendix~\ref{mi:app:transition} gives the acceptance tests.

\subsection{A generalized Barta enclosure on parameter disks}
Set $n=n_0+dp$, $n_0,d\in\mathbb Q$, $d>0$, $|p|\le1$. The Fourier--Taylor contraction for \eqref{mi:eq:finiteR} (Apps.~\ref{mi:app:finite}, \ref{mi:app:transition}) gives $h$ on the complex disk and $r,U>0$ on its real diameter. Thm.~\ref{main:profile} identifies the real profiles.

Set $\mathcal J=r^2(\mathcal A+1)$ with Neumann conditions in $L^2(r^{-2}w^{-1}ds)$. For a cosine polynomial $v$ and $a=a_3$ the residual $E_\lambda=U^2(\mathcal J-a-\lambda)v$ is
\begin{equation}\label{mi:eq:shifted}
 E_\lambda=r^2v_{tt}+D_*v_t+U^2(r^2-a-\lambda)v,
 \quad
 \begin{aligned}
 D_*={}&U[xr^2\cos t+(2mr-r^3)\sin t]\\[-1mm]
 &-mU^2\sin t\cos t.
 \end{aligned}
\end{equation}
Indeed, $\mathcal Av=k^2v_{tt}+(k'-\ell' k)v_t$, where $k'+\ell'k=-mr^{-2}\sin t\cos t$ and $\ell'=-x\cos t/2-D\sin t$. The same formula with any threshold $a$ and $\lambda=0$ defines $\mathcal P_a$.
\begin{lemma}[Shifted Barta bound]\label{mi:lem:shift-barta}
If $v\ge v_0>0$, $U\ge u_0>0$ and $|E_{\bar\lambda}|\le e_0$ for a real candidate shift $\bar\lambda$, then
\[
 |\mathcal C(n)-\bar\lambda|\le\frac{e_0}{u_0^2v_0}.
\]
In particular a fixed sign $\sigma\in\{-1,1\}$ is certified on the real parameter interval if $\sigma\bar\lambda\ge\lambda_0>0$ and $e_0<u_0^2v_0\lambda_0$ throughout.
\end{lemma}
\begin{proof}
Let $\phi>0$ be the principal generalized Neumann eigenfunction, $d\omega=r^{-2}w^{-1}ds$. By self-adjointness and the Neumann conditions,
\[
 (\mathcal C-\bar\lambda)\int v\phi\,d\omega=\int U^{-2}E_{\bar\lambda}\phi\,d\omega.
\]
Consequently
\[
 |\mathcal C-\bar\lambda|\le
 \frac{u_0^{-2}e_0\int\phi\,d\omega}{v_0\int\phi\,d\omega}=\frac{e_0}{u_0^2v_0}.
\]
Under the strict sign test this error is $<\lambda_0$, hence $\sigma\mathcal C>0$.
The same integral identity gives $\operatorname{sgn}(\Lambda_1-a)=\operatorname{sgn}\mathcal P_a$ whenever $v>0$ and $\mathcal P_a$ has a strict constant sign.
\end{proof}
\begin{proposition}[Sign cover]\label{mi:prop:real-signs}
For all real $n\in[2,43/4]$, $\mathcal C(n)<0$. For all real $n\in[45/4,51/4]$, $\mathcal C(n)>0$.
\end{proposition}
\begin{proof}
For each closed disk diameter, the exact profile and trial-function tests of App.~\ref{mi:app:transition} give
\[
 U,r,v>0,\qquad \sigma\bar\lambda\ge\lambda_0>0,\qquad e_0<u_0^2v_0\lambda_0
 \quad\overset{\text{Lem.~\ref{mi:lem:shift-barta}}}{\Longrightarrow}\quad\sigma\mathcal C>0.
\]
The rational endpoints (Table~\ref{mi:tab:cover}) give $\bigcup_{i=1}^{20}I_i^-=[2,43/4]$ and $\bigcup_{i=1}^2I_i^+=[45/4,51/4]$.
\end{proof}

\subsection{Analytic principal eigenpair and transversality}
Let $n=11+p/4$, $|p|\le1$. The certified profile ball has radius $10^{-10}$. Normalize $[v]=1$, where $[\cdot]$ extracts the mean Fourier coefficient. Set
\[
 q=\lambda+J^{-1}(v-1),\quad \lambda=[q],\quad v=1+J(q-[q]),\quad J=(1-\partial_t^2)^{-1}.
\]
At the exact profile, \eqref{mi:eq:shifted} is a bounded polynomial map in $q$. The dyadic arrays $\bar q,Q_e,\mathcal B_e$ in \texttt{anc/transition/local/} give
\[
 q\longmapsto q+\mathcal B_e Q_e E_{[q]},\qquad \|q-\bar q\|\le10^{-6}.
\]
App.~\ref{mi:app:transition} verifies contraction (including the profile error) and invertibility of $Q_e,\mathcal B_e$. The fixed point solves $E_{[q]}=0$. Real positivity of $v$ and Sturm oscillation give
\begin{equation}\label{mi:eq:lambda-error}
 \lambda(p)=\mathcal C(11+p/4)\quad(-1\le p\le1),\qquad
 |\lambda(p)-\bar\lambda(p)|\le10^{-6}\quad(|p|\le1),
\end{equation}
where $\bar\lambda=[\bar q]$ is the rational Taylor polynomial. The exact eigenpair is analytic in the open disk and continuous on its closure.
\begin{proposition}[Local simple crossing]\label{mi:prop:local-crossing}
The function $\mathcal C$ has exactly one zero on $[43/4,45/4]$, lying strictly between $10.97790$ and $10.97794$. Moreover $\mathcal C'(n)>3/50$ for $10.9\le n\le11.1$.
\end{proposition}
\begin{proof}
Let $\bar\lambda=\sum_i b_i p^i$, $\tau=10^{-6}$. By Cauchy's estimate and \eqref{mi:eq:lambda-error},
\[
 \mathcal C'(11+p/4)\ge4\left(b_1-\sum_{i\ge2}i|b_i|s^{i-1}-\frac{\tau}{1-s}\right)>\frac3{50}
 \quad (|p|\le s,\ s=2/5,9/10).
\]
For a direct arithmetic check, the coefficients $2^{54}b_i$, $0\le i\le8$, from the constant Fourier mode of \texttt{data.json}, are
\[
 \begin{array}{r|r@{\qquad}r|r@{\qquad}r|r}
 i&2^{54}b_i&i&2^{54}b_i&i&2^{54}b_i\\\hline
 0&27182203425301&3&59732399022&6&-131546\\
 1&307409735859535&4&-842307837&7&-1277\\
 2&-4226695241760&5&11236007&8&4377
 \end{array}
\]
All higher $b_i$ vanish. Substitution in the preceding lower bound gives, using only rational arithmetic, values greater than $0.06749$ and $0.06649$ for $s=2/5$ and $s=9/10$ respectively, both strictly greater than $3/50$. Put $n_-=10.97790$, $n_+=10.97794$, $p_\pm=4(n_\pm-11)$. The endpoint and exterior tests are
\[
 \begin{aligned}
 \bar\lambda(p_-)+\tau&<0<\bar\lambda(p_+)-\tau,\\
 b_0-9b_1/10+\textstyle\sum_{i\ge2}|b_i|+\tau&<0,\\
 b_0+9b_1/10-\textstyle\sum_{i\ge2}|b_i|-\tau&>0.
 \end{aligned}
\]
Substitution of the same rational coefficients gives $\bar\lambda(p_-)+\tau<-4.37\cdot10^{-7}$ and $\bar\lambda(p_+)-\tau>2.99\cdot10^{-7}$. The exterior expressions on the left are less than $-0.0136$ and greater than $0.0166$, respectively. The last two bounds control $p\in[-1,-9/10]$ and $[9/10,1]$ respectively (the derivative bound gives $b_1>0$). Strict increase on the central interval and the endpoint signs yield exactly one simple zero.
\end{proof}

\subsection{Uniform positive tail}
The large-dimensional Rayleigh test in Sec.~\ref{mi:sec:bridge} extends to smaller real parameters if its coefficient is allowed to vary. Set
\[
 c(\varepsilon)=13-160\varepsilon^2+1500\varepsilon^4,
 \qquad v=1+c(\varepsilon)\varepsilon B,\quad B=w\cos t.
\]
With the normalization \eqref{mi:eq:wexp} and the means and functions $S,V,Z,\widetilde p$ of Sec.~\ref{mi:sec:bridge}, the Rayleigh numerator divided by $\pi$ satisfies
\begin{equation}\label{mi:eq:extended-moment}
 \frac{N_3}{\varepsilon^2}=\frac{[\widetilde p V]}{\varepsilon}
 +2c[\widetilde p Z]+c^2\varepsilon[\widetilde p S]-\frac{c^2}{2}[S].
\end{equation}
This follows by expanding the quadratic form and using $\mathcal A1=0$, $\mathcal AB=-B/2$. The weight normalization matters in the definition of $B$ and is fixed by \eqref{mi:eq:wexp}. No positivity of $v$ is needed, and $v$ is not identically zero since $B$ changes sign. Reflection parity makes the first quotient analytic at zero and the whole scalar expression even in $\varepsilon$.
\begin{proposition}[Extended positive tail]\label{mi:prop:positive-extension}
For every real $n\ge313/25$, $\mathcal C(n)>0$.
\end{proposition}
\begin{proof}
Use \eqref{mi:eq:globalR} with $p=24\varepsilon/5$. App.~\ref{mi:app:transition} certifies
\[
 |p|\le1,\quad \|z-\bar z\|\le2\cdot10^{-8},\quad U,1+\varepsilon y>0
 \quad (p\in[-1,1]).
\]
Invariance and uniqueness give the reflection parity; Thm.~\ref{main:profile} identifies the real profiles. The same appendix verifies \eqref{mi:eq:extended-moment} by coefficient-ball arithmetic:
\[
 0<\varepsilon\le5/24\ \Longrightarrow\ N_3/\varepsilon^2>0
 \ \Longrightarrow\ \mu_{3,N}^{(1)}>0\ \Longleftrightarrow\ \mathcal C>0.
\]
Finally $\varepsilon\le5/24\Longleftrightarrow n\ge313/25$.
\end{proof}
\begin{proof}[Proof of Thm.~\ref{mi:thm:transition}]
By Props.~\ref{mi:prop:real-signs}, \ref{mi:prop:local-crossing}, \ref{mi:prop:positive-extension}, respectively,
\[
 \begin{array}{c|c}
 \text{Range}&\text{Result for }\mathcal C\\ \hline
 [2,43/4]&<0\\\relax
 [43/4,45/4]&\text{unique simple zero }n_*\\\relax
 [45/4,51/4]&>0\\\relax
 [313/25,\infty)&>0
 \end{array}
\]
The first and second intervals meet at $43/4$, the second and third at $45/4$, and the last two overlap because $313/25<51/4$. The sign conclusions of the local proposition agree at both shared endpoints with the Barta covers. Hence the four conclusions establish the global sign pattern and exclude additional zeros. Write $d\mu=w^{-1}ds$ and $Q_3(v)=\langle T_3v,v\rangle$ (in form sense). By \eqref{eq:lambda},
\[
 Q_3(v)\le\mathcal C\int r^{-2}v^2\,d\mu,
 \qquad Q_3(\phi_1)=\mathcal C\int r^{-2}\phi_1^2\,d\mu,
\]
with $\phi_1>0$ the principal generalized eigenfunction. If $\mathcal C<0$, then $Q_3(v)\le\mathcal C R^{-2}\|v\|^2$; if $\mathcal C>0$, then $Q_3(\phi_1)>0$. If $\mathcal C=0$, then $T_3\phi_1=0$, so positivity identifies the principal level. This proves $\operatorname{sgn}\mu^{(1)}_{3,N}=\operatorname{sgn}\mathcal C$.
\end{proof}

\section{Asymptotics and geometric variation}
\subsection{The critical asymptotic coefficients}\label{mi:sec:limit}
\subsubsection{Analytic family and limiting gap}
By Prop.~\ref{mi:prop:global-profile}, the closed branch extends analytically to $\varepsilon=0$, with reflection parity. At zero,
\[
 w_0=e^{-x^2/4-y^2/2},\qquad \mathcal A_\infty=\partial_s^2-(\log w_0)'\partial_s,
 \qquad T_{j,0}=\mathcal A_\infty+\tfrac{3-j}{2}.
\]
On the fixed interval in angle coordinates the form and norm are
\[
 Q_{j,\varepsilon}(v)=-\int_0^\pi \frac{k}{w}|v_t|^2dt+\int_0^\pi \frac{P_j}{kw}|v|^2dt,
 \qquad \|v\|_\varepsilon^2=\int_0^\pi \frac{|v|^2}{kw}dt.
\]
The coefficients are analytic in the uniform norm, $k,w>0$ uniformly near zero, with common domains $H^1$ ($N$) and $H^1_0$ ($D$).
For $Rv(t)=v(\pi-t)$,
\[
 Q_{j,-\varepsilon}(Rv)=Q_{j,\varepsilon}(v),\qquad
 \|Rv\|_{-\varepsilon}=\|v\|_\varepsilon
 \quad\Longrightarrow\quad \mu_{j,N/D}^{(i)}(-\varepsilon)=\mu_{j,N/D}^{(i)}(\varepsilon).
\]
Simple eigenvalues are analytic by regular Sturm--Liouville perturbation theory \cite{Ka,Ze}. The same theorem applies jointly with the pencil parameter $\zeta$ below; a finite cover of a compact $\zeta$-interval gives uniform local expansions, permitting differentiation in $\zeta$.

For $B=w_0\cos t$, the identities $\mathcal A_\infty1=0$ and $\mathcal A_\infty B=-B/2$ give the first two Neumann levels by oscillation. The gap below is used only for $c_3$.
\begin{proposition}[Limiting Neumann gap]\label{mi:prop:global-zero}
At the limiting profile, $\mu_N^{(3)}(\mathcal A_\infty)\le-15/8$.
\end{proposition}
\begin{proof}
For $0<\varepsilon\le1/10$ the profiles of Prop.~\ref{mi:prop:global-profile} belong to $\cS_n$.
The outer radius is $R=\varepsilon^{-1}+y(0)$ and $m=1/(2\varepsilon^2)$, so the boundedness of $y(0)$ gives
$d_0=m/R^2=1/(2(1+\varepsilon y(0))^2)\to1/2$.
The normalized weight only differs from the original one by a constant on each profile, leaving $\mathcal A$ unchanged.
Apply Prop.~\ref{prop:third-gap} with $\alpha=3/4$:
\[
 -\mu_N^{(3)}(\mathcal A_\varepsilon)
 \ge \tfrac{11}{8}+\min\{d_0,\tfrac{11}{32}(1+d_0)\}
 \longrightarrow \tfrac{15}{8}.
\]
The ordered Neumann levels are continuous at zero by the fixed-domain form comparison above.
Taking the limit proves the claim. The optimal choice in this bound is
$\alpha=(\sqrt{19/3}-1)/2$, giving $(5+\sqrt{19/3})/4$; we use the simpler rational bound.
\end{proof}

\subsubsection{Second-order coefficients}
At zero the critical Neumann eigenvalues vanish since $T_{3,0}=\mathcal A_\infty$ and $T_{2,0}=\mathcal A_\infty+1/2$. Both are even and simple. Dots denote differentiation in $\varepsilon$ at zero along the analytic closed branch, at fixed $t$. Put $dW=dt/(kw)$ and use the subscript zero, or suppress it, for limiting data. The analytic dependence here is supplied by the global power series, rather than first-variation shooting equations.
\begin{proposition}[Degree three]\label{mi:prop:c3}
Normalise the degree-three Neumann ground state $v_\varepsilon$ by $v(0)=1$, so $v_0=1$, and let $f$ solve
$\mathcal A_\infty f=-2y$ with $f(0)=f_t(0)=0$. Then $\mu_{3,N}^{(1)}=c_3\varepsilon^2+O(\varepsilon^4)$ with
\[
  c_3=\Big(\int_0^\pi dW\Big)^{-1}\int_0^\pi\Big(2\dot y-3y^2-6+2y\big(f+\dot\lambda\big)\Big)dW,\qquad
  \dot\lambda=\frac{x\dot x}2+y\dot y-\frac{y^3}6-\frac{\dot k}{k}.
\]
In particular $(n-1)\mu_{3,N}^{(1)}\to c_3/2$.
\end{proposition}

\begin{proof}
Self-adjointness and $\mathcal A_\varepsilon1=0$ yield $\mu\int v\,dW_\varepsilon=\int P_3v\,dW_\varepsilon$. At fixed $t$,
\begin{align*}
 P_3&=1-(1+6\varepsilon^2)(1+\varepsilon y_\varepsilon)^{-2}\\
 &=2\varepsilon y+\varepsilon^2(2\dot y-3y^2-6)+O(\varepsilon^3),\\
 v_\varepsilon&=1+\varepsilon f+O(\varepsilon^2),\qquad
 dW_\varepsilon=(1+\varepsilon\dot\lambda+O(\varepsilon^2))dW.
\end{align*}
Here $\dot\lambda=\partial_\varepsilon\log(1/(kw))|_0$ by \eqref{mi:eq:wexp}. Differentiating the eigenvalue equation at zero,
\[
 \dot{\mathcal A}\,1=0,\qquad \dot\mu=0\quad\Longrightarrow\quad \mathcal A_\infty f=-2y,
 \quad f(0)=f_t(0)=0.
\]
The $\varepsilon^2$ coefficient of the integral identity gives $c_3$. Finally $(n-1)\varepsilon^2=1/2$.
\end{proof}

\subsubsection{Protected eigenfunctions and the degree-two pencil}
In the following formulas, the subscript $0$ is suppressed on the limiting profile. Write
$\mathcal A=\mathcal A_\infty$, $B=w_0\cos t$, $E=w_0(y\cos t+x\sin t)$, $M=\int dW$, and use the real
$L^2(dW)$ inner product $\langle\cdot,\cdot\rangle$ and norm. For finite $\varepsilon$, denote
by $B_\varepsilon,E_\varepsilon$ the analogous functions and put
$\sigma_\varepsilon=(1+\varepsilon y)^{-2}$.

\begin{lemma}[Protected identities]\label{mi:lem:protected}
Along the closed branch, with primes denoting arclength, $B_\varepsilon'=-xw_\varepsilon/2$ and
\[
 (T_{1,\varepsilon}+\tfrac12\sigma_\varepsilon-1)E_\varepsilon
 =\frac{1-\sigma_\varepsilon}{2\varepsilon}B_\varepsilon.
\]
At the limiting parameter this becomes $(\mathcal A+\tfrac12)E=yB$.
\end{lemma}
\begin{proof}
The profile equations give $(w\cos t)'=-xw/2$. By Lemma~\ref{lem:protected},
\[
 T_1B_\varepsilon=B_\varepsilon/2,\quad T_0(wH)=wH,\quad
 T_0=T_1+\sigma_\varepsilon/2,\quad
 2\varepsilon wH=B_\varepsilon+\varepsilon E_\varepsilon.
\]
Applying $T_0-1$ to the last identity gives the claim. Since $\sigma_\varepsilon=1-2\varepsilon y+O(\varepsilon^2)$,
the limit is $(\mathcal A+1/2)E=yB$.
\end{proof}

\begin{proposition}[Exact degree-two coefficient]\label{mi:prop:c2}
For the second Neumann eigenvalue of $T_2$,
\[
 \mu^{(2)}_{2,N}=c_2\varepsilon^2+O(\varepsilon^4),\qquad
 c_2=-2-\frac{2\langle yB,E\rangle}{\|B\|^2}<-2.
\]
Equivalently, $\langle yB,E\rangle=2\int_0^\pi w_0y\cos t\,dt-\|yB\|^2$.
\end{proposition}
\begin{proof}
Consider the Neumann pencil $F_\varepsilon(\zeta)=T_{1,\varepsilon}+\zeta\sigma_\varepsilon$.
It joins $T_1,T_0,T_2$ at $\zeta=0,1/2,-1/2-2\varepsilon^2$, respectively. At $\varepsilon=0$ it
is $\mathcal A+1+\zeta$. The second Neumann eigenvalue is simple and equals $1/2+\zeta$ there.
On any compact $\zeta$-interval containing $[-1,1]$, analytic perturbation and reflection give
\[
 \lambda(\varepsilon,\zeta)=\tfrac12+\zeta+\varepsilon^2\varphi(\zeta)+O(\varepsilon^4).
\]
The exact translation and mean-curvature eigenvalues give $\varphi(0)=\varphi(1/2)=0$.
Let $V$ be normalized and $Q_V$ the projection onto $V^\perp$. The reduced resolvent $S=(\lambda-F_\varepsilon(\zeta))^{-1}Q_V$ satisfies
\[
 \partial_\zeta^2\lambda=2\langle (\sigma_\varepsilon-1)V,S(\sigma_\varepsilon-1)V\rangle_{dW_\varepsilon},
\]
since $Q_VV=0$. Under the unitary identification by $(dW_\varepsilon/dW_0)^{1/2}$, analytic perturbation of the isolated simple level gives, uniformly for $\zeta$ in the compact interval,
\[
 V\to B/\|B\|,\qquad S\to(-\mathcal A-\tfrac12)^{-1}_{B^\perp}Q_B
 \quad\text{in norm}.
\]
Using $\sigma_\varepsilon-1=-2\varepsilon y+O(\varepsilon^2)$, comparison of the $\varepsilon^2$ terms yields
\[
 \varphi''(\zeta)=\frac8{\|B\|^2}
 \langle z,(-\mathcal A-\tfrac12)^{-1}_{B^\perp}z\rangle,
 \qquad z=yB.
\]
Reflection gives $z\perp B$. Thus $\varphi''$ is constant and
\[
 \varphi(0)=\varphi(1/2)=0\quad\Longrightarrow\quad
 \varphi(-1/2)=\varphi''/4,\qquad c_2=-2+\varphi''/4.
\]
By Lem.~\ref{mi:lem:protected},
\[
 (\mathcal A+\tfrac12)E=z\quad\Longrightarrow\quad
 (-\mathcal A-\tfrac12)^{-1}_{B^\perp}z=-E+\frac{\langle E,B\rangle}{\|B\|^2}B.
\]
Here $E$ satisfies Neumann conditions by evenness across the endpoints. Substitution yields the formula. At zero,
\[
 y(\pi-t)=-y(t),\quad y_t<0\quad\Longrightarrow\quad y\cos t>0\ (t\ne\pi/2),
 \qquad E=w_0(y\cos t+x\sin t)>0.
\]
Hence $\langle yB,E\rangle>0$ and $c_2<-2$. The alternate quadrature follows from $y\cos t+x\sin t=2k-y\cos t$.
\end{proof}

\subsubsection{Two-level structure and the degree-three coefficient}
Let $G_3=M^{-1}\int(2\dot y-3y^2-6+2y\dot\lambda)\,dW$ be the geometric part of
Prop.~\ref{mi:prop:c3}, and put
\[
 b=B/\|B\|,\quad \Omega=\frac{\langle y,B\rangle^2}{M\|B\|^2},\quad
 y_\perp=y-\langle y,b\rangle b,\quad z_\perp=yB-\langle yB,1\rangle/M.
\]
Both $y_\perp$ and $z_\perp$ belong to $\{1,B\}^\perp$ by reflection and orthogonality.

\begin{proposition}[Two-level bounds]\label{mi:prop:two-level}
The critical coefficients satisfy
\begin{align*}
 c_3&=G_3+8\Omega+\frac4M\langle y_\perp,(-\mathcal A)^{-1}y_\perp\rangle,\\
 c_2&=-2-4\Omega+\frac2{\|B\|^2}\langle z_\perp,(-\mathcal A-\tfrac12)^{-1}z_\perp\rangle.
\end{align*}
If $\mathcal A\le-\gamma I$ on $\{1,B\}^\perp$ for $\gamma>1/2$, then
\[
 G_3+8\Omega\le c_3\le G_3+8\Omega+\frac4{M\gamma}\|y_\perp\|^2,
\]
and the last term in the expression for $c_2$ is between $0$ and
$2\|z_\perp\|^2/((\gamma-1/2)\|B\|^2)$.
\end{proposition}
\begin{proof}
Since $y\perp1$, $f=2(-\mathcal A)^{-1}_{1^\perp}y+\mathrm{const}$ and
\begin{align*}
 c_3-G_3&=\tfrac4M\langle y,(-\mathcal A)^{-1}_{1^\perp}y\rangle,
 & (-\mathcal A)^{-1}B&=2B,\\
 c_2+2&=\tfrac2{\|B\|^2}\langle z,(-\mathcal A-\tfrac12)^{-1}_{B^\perp}z\rangle,
 &(-\mathcal A-\tfrac12)^{-1}1&=-2.
\end{align*}
Decompose $y=\langle y,b\rangle b+y_\perp$ and $z=\langle z,1\rangle/M+z_\perp$.
On $\{1,B\}^\perp$, the spectral theorem bounds the respective inverses by $\gamma^{-1}I$ and $(\gamma-1/2)^{-1}I$.
\end{proof}

The coupling $1\leftrightarrow B$ contributes $( -4\Omega,8\Omega)$ to $(c_2,c_3)$. With $\gamma=15/8$ (Prop.~\ref{mi:prop:global-zero}),
\[
 0\le c_3-G_3-8\Omega\le\tfrac{32}{15M}\|y_\perp\|^2.
\]

\subsubsection{Coefficient extraction at the limiting parameter}
\begin{proposition}[Asymptotics from the global series]\label{mi:prop:global-coeff}
The Fourier--Taylor certificate, without any auxiliary spectral ODE, yields
\[
 -5.763726<c_2<-5.763724,\qquad 1.297325<c_3<1.307364.
\]
\end{proposition}
\begin{proof}
Use the limiting values of $S,V,Z$ in Sec.~\ref{mi:sec:bridge} and denote the normalized angle
average by $[f]=\pi^{-1}\int_0^\pi f(t)\,dt$. Since the support function is $h=y\cos t+x\sin t$,
$E=wh$ at the limit. Thus the moments needed in Props.~\ref{mi:prop:c2} and \ref{mi:prop:two-level} are
\begin{align*}
 M/\pi&=[V],& \|B\|^2/\pi&=[S],& \langle y,B\rangle/\pi&=[yZ],\\
 \langle yB,E\rangle/\pi&=[yhwZ],& \|y\|^2/\pi&=[y^2V].
\end{align*}
All right sides in this display are evaluated at $p=0$. One moment is exact.
In the limit the profile equation gives $k\,ds=-x\,dy/2+y\,dx$. Since $x=0$ at both endpoints,
integration by parts and total turning give
\[
 \pi=\int k\,ds=\tfrac32\int y\,dx
 =\tfrac32\langle y,B\rangle,\qquad
 Y_B=\langle y,B\rangle/\pi=2/3.
\]
The last equality uses $dx=U\cos t\,dt$ and $B=w_0\cos t$.
For $G_3$, Prop.~\ref{mi:prop:c3} or direct expansion of $[P_3V]$ gives
\[
 G_3=\frac{\left.([\widetilde p V]/\varepsilon)\right|_{p=0}}{[V]|_{p=0}}.
\]
The divided moment is odd before division by $\varepsilon$; its value at zero is ten times
its first $p$-coefficient. This identity includes the first variation of the closed profile
and of the measure automatically. Reflection is exact, and the coefficient shift is bounded
in the algebra norm, as in the global moment tests. The $p^0$ coefficient after angle averaging
has error at most the propagated moment-ball radius.
The program \texttt{anc/global/asymptotics.py} uses the four remaining moments and the divided moment, with $Y_B=2/3$,
then rational interval arithmetic for the ratios and for
$\|y_\perp\|^2=\|y\|^2-\langle y,B\rangle^2/\|B\|^2$.
Applying Prop.~\ref{mi:prop:two-level} with $\gamma=15/8$ gives the displayed bounds.
The actual rational moment intervals, widened outwards to twelve decimal places except for the exact moment, are as follows. Denote the six normalized moments by
\[
 M_0=[V],\quad B_0=[S],\quad Y_B=[yZ],\quad
 Y_E=[yhwZ],\quad Y_2=[y^2V],\quad A_0=\left.\frac{[\widetilde p V]}{\varepsilon}\right|_{p=0}.
\]
\begin{center}
\begin{tabular}{lrr}
\toprule
Moment & Lower bound & Upper bound\\\midrule
$M_0$&$2.125955107740$&$2.125955139802$\\
$B_0$&$0.205536377370$&$0.205536405478$\\
$Y_B$&$2/3$&$2/3$\\
$Y_E$&$0.386791229410$&$0.386791269414$\\
$Y_2$&$2.172364744168$&$2.172364841108$\\
$A_0$&$-14.540852435739$&$-14.540850658744$\\\bottomrule
\end{tabular}
\end{center}
The formulas for the final interval arithmetic are
\[
 G_3=A_0/M_0,\quad \Omega=Y_B^2/(M_0 B_0),\quad
 c_2=-2-2Y_E/B_0,\quad P_\perp=Y_2-Y_B^2/B_0>0.
\]
The lower and upper bounds for $c_3$ are $G_3+8\Omega$ and $G_3+8\Omega+32P_\perp/(15M_0)$. Using the displayed intervals, rational addition, multiplication and division (taking the minimum and maximum over interval endpoints) give
\[
 -5.763726<c_2<-5.763724,\qquad
 1.297325<c_3<1.307364.
\]
This last step is checkable directly from the printed table; the table's enclosures are obtained from the global-series ball arithmetic of App.~\ref{mi:app:global}, not from the more precise legacy values.
\end{proof}

\begin{proof}[Proof of Thm.~\ref{mi:thm:C}]
Analyticity and parity follow from the preceding form argument. Props.~\ref{mi:prop:c3}, \ref{mi:prop:c2} and \ref{mi:prop:global-coeff} establish the stated coefficients and asymptotic signs. The integer signs at every dimension follow from \eqref{mi:eq:targets}, by congruence of the generalized angular and $T_3$ quadratic forms.
\end{proof}

\begin{corollary}[Generalized eigenvalue offset]\label{mi:cor:offset}
As $n\to\infty$,
\[
 \Lambda_1(n)=2n+4+c_3+O(n^{-1}),
 \qquad 5.297325<\lim_{n\to\infty}(\Lambda_1(n)-2n)<5.307364.
\]
\end{corollary}
\begin{proof}
Let $\xi(\varepsilon,\delta)=\mu_N^{(1)}(T_3-\delta r^{-2})$. Near $(0,c_3)$ it is jointly analytic, simple and even in $\varepsilon$ by reflection. Since $r^{-2}=\varepsilon^2(1+\varepsilon y)^{-2}$,
\[
 \xi=(c_3-\delta)\varepsilon^2+O(\varepsilon^4),\qquad
 \partial_\delta(\xi/\varepsilon^2)(0,c_3)=-1.
\]
The analytic implicit function theorem yields $\xi(\varepsilon,\delta(\varepsilon))=0$, $\delta=c_3+O(\varepsilon^2)$. The corresponding eigenfunction is positive for small real $\varepsilon$, hence principal for the generalized problem. Therefore
\[
 \Lambda_1-a_3=\delta=c_3+O(n^{-1}),\qquad a_3=2n+4.
\]
\end{proof}

\subsection{Geometric variation at the transition}\label{mi:sec:variation}
We compute the profile variation with respect to $n$ and the derivative of $\mathcal C$ at its zero, independently of the sign certificates.
\begin{proposition}[Radial response]\label{mi:prop:radial}
Let $z_c=\sqrt{2m}$ be the cylindrical radius, $N=(\sin t,\cos t)$ and $F=\langle\partial_n\Gamma,N\rangle$. On the half-profile the normal deformation satisfies
\[
 L_{0,N}F=\frac{\cos t}{r},\qquad
 F=\frac{\cos t}{z_c}-L_{0,N}^{-1}\left(q_r\cos t\right),
 \qquad q_r=\frac{(r-z_c)^2}{2z_c r^2}.
\]
Here $L_{0,N}$ acts in $L^2(w\,ds)$ and is invertible by Thm.~\ref{main:gap}. The residual of cylindrical radial translation is quadratic in $r-z_c$.
\end{proposition}
\begin{proof}
For outward $N$, $T'=-kN$, $N'=kT$ and $k+mN_r/r=\langle\Gamma,N\rangle/2$. At normal speed $F$,
\[
 \dot k=-F''-k^2F,\qquad \dot N=-F'T,\qquad \dot r=F\cos t,\qquad \dot m=1.
\]
Differentiation of the shrinker identity gives
\[
 L_0F=\cos t/r,\qquad L_0=\partial_s^2+\ell'\partial_s+k^2+m\cos^2t/r^2+1/2.
\]
The tangential term differentiates the vanishing shrinker equation; reflection gives $F'(0)=F'(b)=0$. Using $k'+\ell'k=-mr^{-2}\sin t\cos t$,
\[
 L_0\cos t=(1/2+m/r^2)\cos t
 \Longrightarrow L_0(\cos t/z_c)-\cos t/r=q_r\cos t.
\]
Invert $L_{0,N}$ by Thm.~\ref{main:gap}.
\end{proof}
\begin{proposition}[Intrinsic crossing variation]\label{mi:prop:shape}
At a zero of $\mathcal C$, write $a=2(n+2)$, $P=1-a/r^2$, $d\mu=w^{-1}ds$, and let $\psi>0$ satisfy $(\mathcal A+P)\psi=0$ with Neumann conditions. Put $I=\int r^{-2}\psi^2\,d\mu$ and $E=L_{0,N}^{-1}(q_r\cos t)$. Then
\begin{align*}
 I\mathcal C'(n)={}&2\int r^{-2}\left(\frac{a}{z_c r}-1\right)\psi^2\,d\mu
 +\int q_r r'\psi\psi'\,d\mu\\
 &-2\int E\left(kP+\frac{a\cos t}{r^3}\right)\psi^2\,d\mu.
\end{align*}
The second term is strictly positive. No derivative of the principal eigenfunction with respect to $n$ is needed.
\end{proposition}
\begin{proof}
At $\mathcal C=0$, stationarity gives (trial function fixed in a smooth parametrization)
\[
 I\mathcal C'=\partial_n\int(P\psi^2-\psi'^2)\,d\mu.
\]
For radial translation $(0,1/z_c)$ and $\dot n=1$,
\[
 \dot{ds}=0,\quad \dot P=2r^{-2}(a/(z_c r)-1),\quad
 \alpha=\partial_n\log w=\log r+D/z_c,\quad \alpha'=-q_r r'.
\]
The zero-energy equation and Neumann conditions give
\[
 \begin{aligned}
 (w^{-1}\psi\psi')'&=w^{-1}(\psi'^2-P\psi^2),\\
 -\int\alpha(P\psi^2-\psi'^2)\,d\mu&=-\int\alpha'\psi\psi'\,d\mu
 =\int q_r r'\psi\psi'\,d\mu.
 \end{aligned}
\]
The remaining deformation has normal speed $-E$ by Prop.~\ref{mi:prop:radial}. The tangential speed $Y$ contributes $(w^{-1}Y(P\psi^2+\psi'^2))'$; its integral is zero since $Y(0)=Y(b)=0$. At fixed $n$, a normal speed $G$ gives
\[
 \frac{\dot{ds}}{ds}=kG,\qquad \dot{\log w}=-kG,\qquad \dot r=G\cos t.
\]
The kinetic variations cancel, and the normal contribution is $2\int G(kP+a\cos t/r^3)\psi^2\,d\mu$. Take $G=-E$.
Finally,
\[
 r'<0\Longrightarrow P'<0,\qquad
 (w^{-1}\psi')'=-w^{-1}P\psi,\qquad \int P\psi\,d\mu=0.
\]
Thus $P$ changes sign exactly once, from positive to negative. Integration from either endpoint gives $\psi'<0$ in $(0,b)$. Since $q_r\ge0$ and $q_r\not\equiv0$, $\int q_r r'\psi\psi'\,d\mu>0$.
\end{proof}
The remaining inverse-Jacobi term has no established sign; the proof of Thm.~\ref{mi:thm:transition} uses the certificate.

\subsection{Further questions}
Can the variation formula in Section~\ref{mi:sec:variation} and the flux comparison of \cite[Lemma~4.4]{GSR} yield an analytical proof of the crossing? Two related problems are to establish the degree-two and degree-four inequalities throughout the real parameter range and to determine the sign of the next coefficient in $\Lambda_1(n)-2(n+2)-c_3$.
\appendix

\section{Contraction for the polynomial profile equation}\label{mi:app:finite}
The transition proof uses the following contraction and sign tests on parameter disks. The ancillary directory \texttt{finite/} also applies them at the integers $2,\ldots,50$ as an independent check.

\subsection{Contraction}
Use real even Laurent series with $\|f\|=\sum_j|f_j|$ (the full Laurent norm, equal to the cosine norm for cosine polynomials). The algebra inequality holds also for odd complex factors. For $J=(1-\partial_t^2)^{-1}$ and $z=J^{-1}h$, Fourier columns give
\[
 \|J\|,\ \|z\mapsto U\|,\ \|z\mapsto x\|,\ \|z\mapsto r-c\|\le1,\quad \|\partial_t J\|\le1/2.
\]
Rational inputs: $\bar z,Q,\mathcal B$ (finite square block, identity on the tail). Put $\mathcal R=UK-2r/c$, $F=-Q\mathcal R$, $\mathcal N(z)=z-\mathcal BF(z)$ and, on $\|z-\bar z\|\le\rho=2\cdot10^{-9}$,
\[
 \eta\ge\|I-\mathcal BDF(\bar z)\|,\quad Y_0\ge\|\mathcal BF(\bar z)\|,
 \quad L\ge\mathrm{Lip}(\mathcal BDF).
\]
The checked inequalities are
\[
 \eta+L\rho<1,\qquad Y_0+\eta\rho+L\rho^2/2<\rho,\qquad \|Q\bar K-1\|<1.
\]
These imply a fixed point, invertibility of $Q$, and surjectivity (hence invertibility of the finite block) of $\mathcal B$ as in Prop.~\ref{mi:prop:global-profile}. Thus $\mathcal N(z)=z\Rightarrow\mathcal R(z)=0$.

For clarity the derivative has the form $DF=Q\bar K I+J_0J+D_0\partial_tJ$, with multiplication coefficients obtained from differentiating \eqref{mi:eq:finiteR} at the center. Writing $K_h,K_{h_t}$ for partial derivatives in $h,h_t$ (with $t$ fixed), explicitly
\[
 J_0=-2Q\bar K-Q\bar U K_h+2Q\cos t/c,
 \quad D_0=-Q\bar U K_{h_t}-2Q\sin t/c.
\]
At the center, $K_h=(\bar r\sin^2t+\bar x\sin t\cos t+2\bar r\cos^2t)/c$ and $K_{h_t}=-(\bar r\sin t\cos t+\bar x\sin^2t)/c$. The script represents odd Fourier series using a factor $i$, which does not change norms. The column defects are checked for $0\le j\le J_{\max}=\max(128,N+1)$, where $N$ is the highest preconditioned mode. For higher columns the bound is
\[
 \|\mathcal B\|\left(\|Q\bar K-1\|+\frac{\|J_0\|+J_{\max}\|D_0\|}{1+J_{\max}^2}\right).
\]
The scalar factors decrease for $j\ge J_{\max}$. In the ball, $\|DK\|\le(3(\|\bar r\|+\rho)+\|\bar x\|+\rho)/c$ and $\|D^2K\|\le4/c$, so the product rule gives
\[
 L=\|\mathcal B\|\|Q\|\left(2\frac{3(\|\bar r\|+\rho)+\|\bar x\|+\rho}{c}+4\frac{\|\bar U\|+\rho}{c}\right)
\]
is a valid Lipschitz bound. The displacement is bounded by $\|\mathcal B\|\|Q\|\|\mathcal R(\bar z)\|$.

\subsection{Pointwise signs}
For $x,r,U$ the coefficient error is at most $\rho$. Propagate through $\mathcal P_a$ by
\[
 \|fg-f_0g_0\|\le\|f_0\|e_g+\|g_0\|e_f+e_fe_g.
\]
Round the center coefficients to denominator $2^{60}$; add the sum of absolute rounding errors to $e$.
With $C=\cos t\in[-1,1]$ and Chebyshev polynomials $T_j$,
\[
 f_0(C)=\sum_j f_jT_j(C),\quad \|f_0'\|_\infty\le L_1=\sum_j j^2|f_j|,
 \quad\|f_0''\|_\infty\le L_2=\sum_j j^4|f_j|.
\]
For a dyadic cell $[b-a,b+a]$, a strict lower bound is
\[
 f_0(b)-e-\min\{L_1a,\ |f_0'(b)|a+L_2a^2/2\}.
\]
Bisect if the bound is nonpositive; accepted cells cover $[-1,1]$. Apply to $r,U,v$ and $\pm\mathcal P_a$. Finally
\[
 0<R\le c+\bar h(0)+\rho,\qquad (c+\bar h(0)+\rho)^2<3(n+3).
\]
All these tests are exact; numerical candidate generation is untrusted.

\section{Rational checks for the global certificate}\label{mi:app:global}
In \texttt{anc/global/}, the files \texttt{verify.py}, \texttt{moments.py} and \texttt{coefficients.json}
contain all inputs and checks for Sec.~\ref{mi:sec:bridge}. All coefficients are rational; floating point
is used only for display. Run \texttt{python3 asymptotics.py} in the global directory without \texttt{-O}.

\subsection{Contraction bounds}
Write $\bar h=J\bar z$, $\bar U=(2J-I)\bar z$, $\bar y=Y\bar h$, $\bar K=K(\bar z)$.
Differentiation gives $DF=Q\bar K+c_JJ+c_KK_1J+c_YYJ$, where the multiplication coefficients are
\[
 c_J=-2Q\bar K-\varepsilon Q\bar U\bar y,\quad c_K=-Q\bar U,\quad
 c_Y=-\varepsilon Q\bar U\bar h+2\varepsilon Q.
\]
The norm of $I-\mathcal BDF$ is the supremum of absolute column sums in the cosine basis.
Only the input columns $p^0\cos jt$ need checking: all the operators commute with multiplication by
$p$, which preserves the coefficient norm. For $j\le28$ these columns are computed exactly.
For $j>28$, $\mathcal B$ is the identity on the input mode. The error is bounded by
\[
 \|\mathcal B\|\left(\|Q\bar K-1\|+
 \frac{\|c_J\|+(2+j/2)\|c_K\|+(1+j)\|c_Y\|}{1+j^2}\right).
\]
The bound decreases for $j\ge28$; it uses the elementary Fourier-column bounds for $K_1,Y,J$.
On the radius-$\rho$ ball, the product rule gives
\[
 \|D^2R\|\le2\left(2+\frac{\|\bar y\|+\|\bar h\|+2\rho}{10}\right)
                 +\frac{\|\bar U\|+\rho}{5}.
\]
Multiply by $\|\mathcal B\|\|Q\|$ to bound the derivative Lipschitz constant. The displacement is at most
$\|\mathcal B\|\|Q\|\|R(\bar z)\|$. Put $\delta_K=(2+(\|\bar y\|+\|\bar h\|+\rho)/10)\rho$. The checks verify
\[
 \|Q\bar K-1\|+\|Q\|\delta_K<1,\quad \bar K(0,0)>\delta_K,\quad
 1-(\|\bar y\|+\rho)/10>0.
\]
Thus $K>0$ throughout the real rectangle.

\subsection{Pointwise bounds}
The script proves $\|\bar h\|+\rho<3/2$. Positivity of $U=2(1+\varepsilon y)/K$
has already followed from the equation, and monotonicity $y_t=-U\sin t<0$ gives $|y|<3/2$
by evaluation at the tips. No separate numerical upper or lower bound on $k$ or upper bound on $x$ is used for the limiting spectral gap.

\subsection{Moment bounds}
Polynomial balls have a full coefficient $\ell^1$ error bound. Addition adds errors; multiplication of
centers $a,b$ and radii $r_a,r_b$ has radius $\|a\|r_b+\|b\|r_a+r_ar_b$ before truncation.
Discarded coefficients and dyadic rounding errors are added in absolute value. The script truncates at
parameter degree $14$ and Fourier degree $84$. For $q_*=\varepsilon y$, $\|q_*\|<1/5$,
\[
 \log w=-\tfrac14(h^2+h_t^2)+y^2\sum_{j\ge0}\frac{(-1)^{j+1}q_*^j}{2(j+2)}.
\]
The logarithm series and $(1+q_*)^{-2}=\sum_{j\ge0}(-1)^j(j+1)q_*^j$ are truncated at $j=20$.
For $r=\|q_*\|$, their tails are bounded by $r^{21}/(46(1-r))$ and $r^{21}(22-21r)/(1-r)^2$.
Exponentials are truncated at degree $26$, with tail bounded by $M^{27}/(27!(1-M/28))$ for input norm $M<28$.
Averaging an even Fourier series extracts its constant Fourier coefficient. For an exactly odd scalar
series in $p$, projection onto odd powers followed by division by $\varepsilon=p/10$ is a coefficient shift
of norm $10$. Parity of the exact functions follows from Prop.~\ref{mi:prop:global-profile}.
These operations give the uniform enclosure $1.76<N_3/\varepsilon^2<3.56$ used in Prop.~\ref{mi:prop:large}. To expose the arithmetic margin, the exact calculation gives the following weakened rational bounds:
\[
 \begin{aligned}
 \|R(\bar z)\|&<4.516\cdot10^{-11},&
 \|Q\bar K-1\|&<2.492\cdot10^{-8},\\
 \|\mathcal B\|&<3.763,&\eta&<0.256386,\\
 Y_0&<2.00410\cdot10^{-10},&L&<22.489,\\
 1.7625508&<N_3/\varepsilon^2<3.5585058.&
 \end{aligned}
\]
All bounds follow from rational coefficient sums and the ball operations specified above. The last enclosure includes the propagated coefficient error (less than $3.137\cdot10^{-6}$). In particular, the sign test uses a strict margin independent of the dimension. The limiting moment bounds used for the asymptotic coefficients are displayed in Sec.~\ref{mi:sec:limit}.

\section{Exact certificates for the continuous transition}\label{mi:app:transition}
All arrays in \texttt{anc/transition/} are rational; the rounded diagnostics below are not acceptance tests.

\subsection{Profile disks and high Fourier tails}
Use the Fourier--Taylor norm $\|f\|=\sum_{i\ge0,j\in\mathbb Z}|f_{ij}|$, $m=n_0-1+dp$, $z=J^{-1}h$. App.~\ref{mi:app:finite} applies in this algebra. Each block commutes with multiplication by $p$, an isometric shift; hence its norm is controlled by the full column sums for $\cos jt$. Each accepted rational radius $\rho$ satisfies the contraction, displacement and invertibility tests, with
\[
 \|x-\bar x\|,\ \|r-\bar r\|,\ \|U-\bar U\|\le\rho.
\]

For most negative disks a sharper high-mode estimate is used. Write $DF=Q\bar K I+J_0J+D_0\partial_t J$ as in App.~\ref{mi:app:finite} and let $\mathcal B$ act as identity above mode $N$. For a multiplier $f$, write $\operatorname{tail}_k(f)=\sum_{i,|j|\ge k}|f_{ij}|$. For $j>J_{\max}>N$, the identity defect before applying $\mathcal B$ is bounded by
\[
 \|Q\bar K-1\|+\frac{\|J_0\|+J_{\max}\|D_0\|}{1+J_{\max}^2}.
\]
The additional low-output contribution from $\mathcal B-I$ is bounded by
\[
 (\|\mathcal B\|+1)\left(\operatorname{tail}_{J_{\max}-N}(Q\bar K)
 +\frac{\operatorname{tail}_{J_{\max}-N}(J_0)+J_{\max}\operatorname{tail}_{J_{\max}-N}(D_0)}{1+J_{\max}^2}\right).
\]
Indeed a high input mode can enter the low block only via Fourier coefficients with magnitude at least $J_{\max}-N$; the scalar factors $1/(1+j^2)$ and $j/(1+j^2)$ decrease for $j\ge1$. All remaining columns are evaluated exactly. This estimate is used only where the manifest selects the refined verifier; other disks use the original bound of App.~\ref{mi:app:finite}.

Recenter in $p$ on dyadic subintervals by exact binomial expansion. The rational mesh for the centered cosine polynomial uses $|T_j'(c)|\le j^2$; subtract the full nonconstant Taylor norm and certified error. Recursive bisection covers the real rectangle. Coefficient-ball evaluation of \eqref{mi:eq:shifted} includes truncation and rounding errors. Acceptance:
\[
 U,r,v>0,\qquad \sigma\bar\lambda\ge\lambda_0>0,\qquad e_0<u_0^2v_0\lambda_0.
\]

\begin{table}[ht]
\centering\small
\begin{tabular}{@{}lll@{}}\toprule
Domain & Number of disks & Sign/result\\\midrule
$[2,65/32]$ & 1 & negative\\
$[65/32,3]$ & 7 & negative\\
$[3,5]$ & 5 & negative\\
$[5,25/4]$ & 2 & negative\\
$[25/4,37/4]$ & 3 & negative\\
$[37/4,43/4]$ & 2 & negative\\
$[43/4,45/4]$ & 1 & unique simple crossing\\
$[45/4,51/4]$ & 2 & positive\\
$[313/25,\infty)$ & 1 & positive (inverse-dimension disk)\\\bottomrule
\end{tabular}
\caption{Exact real-domain cover. Each multi-disk row consists of consecutive closed rational intervals. The input filenames and manifest specify the individual endpoints, checked by \texttt{check\_coverage.py}.}\label{mi:tab:cover}
\end{table}

\subsection{Complex eigenpair certificate near eleven}
The local profile uses the original profile tail estimate with $J_{\max}=128$. The profile contraction has radius $10^{-10}$, derivative defect less than $0.106$ and displacement less than $1.9\cdot10^{-11}$. The eigenpair map has $F_e=-Q_eE_{[q]}$, where $v=1+J(q-[q])$. At the center its derivative on the constant Fourier input is $Q_e U^2v$. On input $e_j=\cos jt$, $j\ge1$, it is
\[
 Q_e r^2 e_j+\frac{-Q_e(r^2+P_*)e_j-Q_e D_*\partial_t e_j}{1+j^2},
 \qquad P_*=U^2(r^2-a-\bar\lambda).
\]
(The signed Laurent implementation stores odd factors divided by $i$.) In particular this derivative has leading multiplier $Q_e r^2$ and the same high-mode estimate as above, with lower-order multipliers $-Q_e(r^2+P_*)$ and $-Q_e D_*$. The constant-input and other columns are bounded with the certified profile errors. The nonlinear term of $F_e$ in $q$ is only the product $[q]J(q-[q])$ multiplied by $Q_eU^2$, so $2\|\mathcal B_e\|\|Q_e\|\|U^2\|$ bounds the derivative Lipschitz constant. The exact checks establish multiplier invertibility and the contraction tests with eigenpair radius $10^{-6}$. Rounded upper bounds for the defect and displacement are $0.105$ and $3.25\cdot10^{-7}$, respectively. The real trial eigenfunction is bounded below by a rational mesh after subtracting the full Taylor and eigenpair error. This proves \eqref{mi:eq:lambda-error}; no estimate of an inverse shape Jacobi field is needed.

The verifier uses the exact $b_i$ and the inequalities of Prop.~\ref{mi:prop:local-crossing} ($s=2/5,9/10$, bracket and exterior signs). Rounded diagnostics:
\[
 \inf_{|p|\le2/5}\mathcal C'(11+p/4)>0.06749,\quad
 \begin{cases}
 \mathcal C(10.97790)<-4.3\cdot10^{-7},\\
 \mathcal C(10.97794)>2.9\cdot10^{-7}.
 \end{cases}
\]
Acceptance uses the rational inequalities, not the rounded values.

\subsection{Extended Rayleigh certificate}
The profile contraction uses the estimates of App.~\ref{mi:app:global} with radius $|\varepsilon|\le5/24$, and profile error $2\cdot10^{-8}$. The derivative columns through 128 and the original explicit tail bound certify defect less than $0.569$, displacement less than $5.05\cdot10^{-9}$, and derivative Lipschitz bound less than $33$. The invariant rational center and equation give reflection parity by uniqueness in the invariant ball. The exact positivity checks show $U>0$, $1+\varepsilon y>0$ on the real diameter. The moment calculation uses the same logarithm, inverse-square and exponential series as in App.~\ref{mi:app:global}, with logarithm and inverse-square truncation degree $36$, exponential degree $26$, Taylor degree $24$ and Fourier degree $84$. Here $\|\varepsilon y\|<1/2$. The series tails are the corresponding versions of the bounds in App.~\ref{mi:app:global}, with $21$ replaced by $37$, $46$ by $78$ and $22-21r$ by $38-37r$. Reflection makes $[\widetilde p V]$ odd, so projection onto its odd part and division by $\varepsilon=(5/24)p$ multiply the algebra error by at most $24/5$. Projecting the final scalar onto its even part cannot increase the error. On writing $q=p^2$, the interval Horner evaluation on the 256 closed rational intervals $[j/256,(j+1)/256]$ subtracts the full ball error. It gives a positive lower bound for \eqref{mi:eq:extended-moment} (rounded diagnostics: error $0.00044647$ and lower bound $0.00962542$). This is the uniform test used in Prop.~\ref{mi:prop:positive-extension}.

\section{Compact certificates for the integer index}\label{mi:app:compact}
Here we give the rational inputs and acceptance tests for Propositions~\ref{mi:prop:lower} and \ref{mi:prop:cubic}. The two programs in Appendix~\ref{app:reproduction} use exact rational comparisons. Displayed diagnostic bounds are rounded outwards.

\subsection*{Ball arithmetic}
Coefficient balls are pairs $f+\delta\mathbb B$, where $f$ is a finite Laurent polynomial in $e^{it}$ (and, in App.~\ref{mi:app:cubic}, in the parameter $p$), with coefficients on a fixed dyadic or decimal grid, $\delta\ge0$, and $\|f\|=\sum|f_{ij}|$. After each operation, coefficients outside the degree box are discarded and the rest rounded to the grid (ties to even); the sum of all discarded and rounding amounts is added to $\delta$, rounded upward. Addition adds radii; multiplication uses $\|f\|\delta_g+\|g\|\delta_f+\delta_f\delta_g$; a bounded linear map of norm at most $\Lambda$ multiplies the radius by $\Lambda$. Inverses of balls with positive constant center $a_0$ use $q=1-A/a_0$ and a finite Neumann series with the explicit geometric tail. Exponentials and logarithms use Taylor polynomials with the explicit tails $T^{N+1}/((N+1)!(1-T/(N+2)))$ and $\|s\|^{N+1}/((N+1)(1-\|s\|))$. Means $[\cdot]$ are zero Laurent coefficients.

\subsection{Lower integer dimensions}\label{mi:app:lower}
For $2\le n\le10$ use the support-function form \eqref{mi:eq:finiteR} with rational center $c_0$ and the bounded unknown $z=(1-\partial_t^2)h$; with $J=(1-\partial_t^2)^{-1}$, the operators $J$, $(1+\partial_t^2)J$, $z\mapsto x$ and $z\mapsto r-c_0$ have norm at most one. The only stored inputs are $c_0$ and the nineteen integers $c_j$ of
$\bar h=10^{-10}\sum_{j=0}^{18}c_j\cos jt$:
\begingroup\small
\begin{verbatim}
n=2  c0=1.414  11950027940 4864235611 2578832796 -305313375 -151463700 75404233
               8884727 -18601037 3112669 3987534 -2096775 -526231 819883 -99466
               -238681 114486 43903 -55812 3626
n=3  c0=2.0    11869853270 3396611173 2269518759 -195935505 -138539203 46841281
               14431250 -12028297 -692381 3052896 -507138 -714047 312975 135147
               -128251 -10326 43545 -7704 -12457
n=4  c0=2.449  11845738650 2768455489 2168023660 -154379826 -134697496 36595443
               16069552 -9560020 -1798479 2557194 -25382 -669761 137900 163932
               -73840 -34430 30014 4563 -10614
n=5  c0=2.828  11834125985 2393592201 2117492417 -131241289 -132832472 30992931
               16844309 -8171270 -2323715 2242061 208552 -616639 48494 164979
               -43185 -41386 20654 9076 -8211
n=6  c0=3.162  11827295516 2137775794 2087231840 -116058906 -131727416 27349337
               17294346 -7251887 -2630199 2019895 346878 -570915 -5809 159870
               -23670 -43326 14189 10997 -6270
n=7  c0=3.464  11822797866 1948757762 2067079788 -105135748 -130995632 24741672
               17588055 -6585929 -2830962 1852657 438285 -532862 -42296 153419
               -10189 -43430 9521 11842 -4762
n=8  c0=3.742  11819612335 1799025582 2052695263 -96798804 -130475059 22758323
               17794708 -6075002 -2972634 1720969 503188 -501018 -68502 146978
               -328 -42793 6009 12179 -3577
n=9  c0=4.0    11817237861 1685479151 2041911916 -90168713 -130085685 21184923
               17947964 -5667023 -3077946 1613822 551656 -474026 -88236 140949
               7195 -41852 3277 12258 -2629
n=10 c0=4.243  11815399688 1585084442 2033527721 -84734012 -129783419 19897578
               18066128 -5331510 -3159299 1524447 589232 -450838 -103631 135426
               13121 -40801 1095 12198 -1857
\end{verbatim}
\endgroup
\emph{Preconditioner.} Let $Q$ be the center of the ball for $c_0\bar U/(2\bar r)$, keeping modes $|j|\le36$ rounded to $10^{-12}$. At $\bar z$ the $j$th derivative column of $Q\mathcal R$ is
\[
 Q\bar K(2J-I)e_j+A_X\,XJe_j+A_Y\,YJe_j,\quad
 A_X=Q\bar U\bar rS_1/c_0,\quad A_Y=Q(\bar U(\bar XS_1+2\bar rC)-2)/c_0,
\]
in the Laurent representation $S_1=iS$, $X=x/i$, $Y h=hC-h_tS$. Project the first eight columns on the first eight modes, round to $10^{-10}$, invert exactly, round the inverse to $10^{-8}$; $P$ is this block and $-I$ on higher modes, and $\mathcal N(z)=z-PQ\mathcal R(z)$.

\emph{Contraction.} With $\tau=1/250$ and $\rho=2\cdot10^{-9}$, the defect $\eta\ge\|D\mathcal N(\bar z)\|$ is computed exactly for columns $j<160$ and bounded by
$\|P\|\bigl(\|Q\bar K-1\|+2\|Q\bar K\|/(1+160^2)+161(\|A_X\|+\|A_Y\|)/(1+160^2)\bigr)$ beyond. On $\|z-\bar z\|\le\tau$ the Lipschitz bound is
$\mathcal L_*=\|P\|\|Q\|\bigl(2(3(\|\bar r\|+\tau)+\|\bar X\|+\tau)+4(\|\bar U\|+\tau)\bigr)/c_0$. The rounded Newton iterates $z_{i+1}=z_i-\operatorname{ctr}(PQ\mathcal R(z_i))$ stop when $d_i=\|z_i-\bar z\|$ and $q_i=\eta+\mathcal L_*(d_i+\rho)$ satisfy $d_i+\rho<\tau$, $q_i<1$ and $\|PQ\mathcal R(z_i)\|+q_i\rho<\rho$:
\[
\begin{array}{c|rrrrrr}
 n&\eta<&\mathcal L_*<&\text{steps}&d_i<&q_i<&\|PQ\mathcal R(z_i)\|<\\\hline
2&.306&234&7&.001688&.699&7.72\cdot10^{-11}\\
3&.224&122&5&.000567&.292&2.67\cdot10^{-10}\\
4&.202&93&4&.000320&.231&1.110\cdot10^{-9}\\
5&.190&80&4&.000270&.211&8.39\cdot10^{-10}\\
6&.182&73&4&.000282&.202&7.19\cdot10^{-10}\\
7&.177&67&4&.000290&.196&6.25\cdot10^{-10}\\
8&.173&63&4&.000290&.191&5.50\cdot10^{-10}\\
9&.169&60&4&.000286&.186&4.88\cdot10^{-10}\\
10&.167&58&4&.000279&.183&4.40\cdot10^{-10}
\end{array}
\]
In all rows $\|Q\bar K-1\|<0.0016$, so $Q$ and $P$ are invertible and the fixed point solves \eqref{mi:eq:finiteR}. The center lower bounds for $r,U$, checked on $\cos t\in[-1,1]$ by dyadic subdivision with $|T_j'|\le j^2$ and the ball radius subtracted, exceed $0.02$. Thm.~\ref{main:profile} identifies the profile; its maximum radius is at $t=0$.

\emph{Moments.} With $r_0$ the constant center coefficient of $r$, use $w=(r/r_0)^me^{-\phi}$, $\phi=(r^2+x^2-r_0^2)/4$. If $\|r/r_0-1\|<1$, form $\log w$ by the logarithmic series to degree $160$; otherwise use the integer power and the inverse recurrence. Exponentials separate the constant center and use Taylor degrees $80$ and $100$. Then $F=r^2(a_3+dr^2)^{-1}$, and $M,N,E_0,E_1,E_2$ and $[(U/w)r^2(r^2-a_2-4S^2)]$ are zero coefficients of the resulting balls. The acceptance tests use $s_{0,-}=M_--(1+d)E_{0,+}$, $s_{1,-}=N_--(\tfrac12+d)E_{2,+}$ and $\Delta_-=s_{0,-}s_{1,-}-(1+d)(\tfrac12+d)\max|E_1|^2$; the table of Prop.~\ref{mi:prop:lower} records outward-rounded values.

\subsection{The uniform cubic certificate}\label{mi:app:cubic}
Use \eqref{mi:eq:globalR} with $p=\varepsilon/\sigma$ in the coefficient norm of this appendix. Write $J=(1-\partial_t^2)^{-1}$, $z=J^{-1}h$, $Xh=x$ and $Yh=y$. The Fourier columns give $\|J\|,\|(1+\partial_t^2)J\|,\|YJ\|,\|XJ\|\le1$ and $\|K_1J\|\le2$. The seed is
\[
 \bar h=10^{-10}\sum_{i=0}^7p^i\sum_{k\ge0}c_{ik}\cos\bigl((2k+(i\bmod2))t\bigr)
\]
with rows
\begingroup\small
\begin{verbatim}
0: 11800961900 1966532872 -127379729 18978196 -3792732 886099 -228314 62929
   -18221 5479 -1697 539 -174 57 -19
1: 1504185948 -78263768 18306543 -4972557 1467921 -457073 147713 -49066 16647
   -5743 2009 -711 254
2: 12783536 60242568 -2154509 -793848 556275 -264258 113447 -46751 18886 -7548
   2998 -1187
3: 2618206 -1923202 509781 -76108 -19080 26099 -17289 9463 -4738 2253
4: 187436 43311 -5878 -24705 12401 -2597 -1114 1736
5: 69447 10970 3015 -631 -415 298
6: 2171 5689 -1915 332 39
7: 187 -193 145
\end{verbatim}
\endgroup
The multiplier is $Q=\frac{\bar U}2\sum_{l=0}^4(-\varepsilon\bar y)^l$, and $P=-I$ on modes $j\ge5$ and
\[
 P|_{0\le j\le4}=\tfrac1{100}\begin{pmatrix}
50&0&0&0&-1\\0&243&0&2&0\\-80&0&-246&0&-6\\
0&-74&0&-144&0\\29&0&38&0&-120\end{pmatrix},\qquad \|P\|=\tfrac{317}{100}.
\]
The derivative-defect columns $e_j-PD_j$, $D_j=Q\bar K(2J-I)e_j+Q\bar UK_1Je_j+\varepsilon Q\bar U\bar yJe_j+\varepsilon Q(\bar U\bar h-2)YJe_j$, have norms at most
\[
 .893,\ .440,\ .323,\ .313,\ .213,\ .303,\ .248,\ .200,\ .172,\ .147,\ .131,\ .116,\ .105,\ .096,\ .088,\ .082
\]
for $j=0,\ldots,15$, and for $j\ge16$ at most
\[
 \|P\|\Bigl(\|Q\bar K-1\|+\frac2{1+j^2}+\frac{(j+3)\|Q\bar U\|}{2(1+j^2)}+\sigma\frac{\|Q\bar U\bar y\|+(j+1)\|Q(\bar U\bar h-2)\|}{1+j^2}\Bigr)<.427,
\]
with $\|Q\bar K-1\|<.004875$, $\|Q\bar U\|<2.860$, $\|Q\bar U\bar y\|<1.943$, $\|Q(\bar U\bar h-2)\|<.983$. Hence $\|D\mathcal N(\bar z)\|<.893$, and on $\|z-\bar z\|\le.004$ the derivative has Lipschitz constant less than $29$. Five rounded Newton steps on the grid $10^{-16}$, with Laurent box $0\le i\le20$, $|j|\le90$, give
\[
 \|z_5-\bar z\|<3.05\cdot10^{-4},\qquad \|PQ\mathcal R(z_5)\|<6.3\cdot10^{-11},
\]
and with $\rho=10^{-9}$: $\|D\mathcal N\|<.893+29(.000305+\rho)<.902$ and $6.3\cdot10^{-11}+.902\rho<\rho$. The fixed point satisfies $\|z-\bar z\|<.000306$, $U\ge2(1.18009619)-2.258-.000306>0$ and $|\varepsilon y|<\sigma(1.846+.000306)<1$; the parity $h(-p,\pi-t)=h(p,t)$ holds because all data preserve the invariant subalgebra. At the tip, $R-\varepsilon^{-1}=h(0)\le\|h\|<1.561$, which gives the radius bound of Prop.~\ref{mi:prop:cubic}.

\emph{Moments.} Normalize $w=e^{-\phi}$ by \eqref{mi:eq:wexp}, so $\phi=\frac{x^2}4+\frac{y^2}2+y^2\sum_{j\ge1}\frac{(-\varepsilon y)^j}{2(j+2)}$; truncate this series and $(1+\varepsilon y)^{-2}$ at degree $27$ with the tails $A^{28}/(60(1-A))$ and $A^{28}(29-28A)/(1-A)^2$, $A=\|\varepsilon y\|<.413$. Exponentials of $\pm(\phi-13/20)$ use degree $22$ and $e^{\pm13/20}$ degree $24$. Then $Z_0=Ue^{\phi}$, $Z_1=U\cos t$, $Z_{l+1}=Z_le^{-\phi}\cos t$. The odd part of $[\widetilde PZ_0]$ is divided by $\varepsilon=\sigma p$ by a coefficient shift. The final $H$ ball has radius below $.00009$ and center $\sum_{i=0}^{10}h_iq^i$ with Bernstein coefficients $\beta_k=\sum_{i\le k}h_i\binom ki/\binom{10}i$:
\[
\begin{array}{r|rr}
i&h_i&\beta_i\\\hline
0&2.7640043482&2.7640043482\\
1&-4.6289816354&2.3011061846\\
2&2.7446393467&1.8992000066\\
3&-1.1972308247&1.5483088904\\
4&.4102422293&1.2404094472\\
5&-.1168705017&.9689680502\\
6&.0358070268&.7286475734\\
7&-.0087595491&.5151116424\\
8&-.0004326402&.3248437884\\
9&-.0000041806&.1548888630\\
10&-.0000001044&.0024135148
\end{array}
\]
Hence $H>.0024-.00009>23/10000$ for $0\le p\le1$.

\section{Reproduction and proof dependencies}\label{app:reproduction}
For Theorem~\ref{mi:thm:main}, run the following commands from the directory containing \texttt{anc/} with Python~3 and assertions enabled.
\begin{verbatim}
python3 -I anc/compact/verify_lower_dimensions.py
python3 -I anc/compact/verify_cubic_tail.py
\end{verbatim}
Both use only the standard library. For the supplementary geometric proof run \path{anc/compact/verify_radius_bound.py} in the same way. For Theorems~\ref{mi:thm:transition} and \ref{mi:thm:C}, install \path{anc/requirements.txt} and run \texttt{bash anc/run\_all.sh}. This also checks the earlier integer certificates. The verifiers use fixed rational inputs and control whole intervals. Candidate generation plays no role in the proof. See \path{anc/README_ARXIV.md} for replay instructions and \path{anc/reviewer/} for independent checks.
\begin{table}[htbp]
\centering\small
\begin{tabular}{@{}>{\raggedright\arraybackslash}p{0.31\linewidth}>{\raggedright\arraybackslash}p{0.35\linewidth}>{\raggedright\arraybackslash}p{0.26\linewidth}@{}}
\toprule
Verification component & Exact acceptance tests & Mathematical use\\\midrule
\texttt{compact/}\allowbreak\texttt{verify\_lower\_dimensions.py} &
Nine contractions; signs of $L,s_0,s_1,\Delta$ &
Prop.~\ref{mi:prop:lower}; index for $2\le n\le10$\\
\texttt{compact/}\allowbreak\texttt{verify\_cubic\_tail.py} &
One parameter-disk contraction; Bernstein bound for $H$; tip radius &
Prop.~\ref{mi:prop:cubic}; index for $n\ge11$\\
\midrule
\texttt{global/asymptotics.py} &
Uniform profile contraction and rational moment bounds &
Props.~\ref{mi:prop:global-profile}, \ref{mi:prop:large}, \ref{mi:prop:global-coeff}; asymptotic coefficients\\
\texttt{transition/} sign covers &
22 parameter disks; exact shifted Barta tests &
Prop.~\ref{mi:prop:real-signs}; exterior signs below and above the crossing\\
\texttt{transition/local/} &
Complex profile and eigenpair contraction; Cauchy derivative and bracket &
Prop.~\ref{mi:prop:local-crossing}; unique simple crossing\\
\texttt{transition/positive\_tail/} &
Uniform contraction and Rayleigh moment inequality &
Prop.~\ref{mi:prop:positive-extension}; positivity for $n\ge313/25$\\
\texttt{transition/}\allowbreak\texttt{check\_coverage.py} &
Exact endpoint equalities and overlaps &
Thm.~\ref{mi:thm:transition}; no uncovered real parameters\\
\texttt{finite/verify.py} (49 inputs) &
Contraction, positivity, 58 Barta tests, 49 radius tests &
Independent check for $2\le n\le50$\\
\bottomrule
\end{tabular}
\caption{Certificate-to-proof map (paths relative to \texttt{anc/}). The first two rows, together with the comparisons in Sections~\ref{sec:input} and \ref{mi:sec:scalar}, prove the integer index and nullity.}
\label{tab:certificate-map}
\end{table}

\section*{Statements and Declarations}
\noindent\textbf{Funding.} This study was financed in part by the Coordena\c{c}\~ao de Aperfei\c{c}oamento de Pessoal de N\'ivel Superior -- Brasil (CAPES) -- Finance Code 001, through master's and doctoral scholarships.

\noindent\textbf{Competing interests.} The author declares no relevant financial or non-financial competing interests.

\noindent\textbf{Use of generative AI.} OpenAI language-model and programming-assistance tools aided mathematical exploration, proof development and checking, symbolic calculations, verification software and writing. The mathematical evidence is the stated proof and exact-arithmetic certificates. The author takes responsibility for all arguments, results and conclusions.

\noindent\textbf{Data and code availability.} The ancillary files contain the rational inputs, verification programs, replay logs and instructions (App.~\ref{app:reproduction}). No external experimental data are used.


\begin{thebibliography}{99}
\bibitem{An} Angenent, S.~B.: Shrinking doughnuts. In: Nonlinear Diffusion Equations and Their Equilibrium States, 3 (Gregynog, 1989), Progr. Nonlinear Differential Equations Appl. \textbf{7}, pp.~21--38. Birkh\"auser, Boston (1992). \url{https://doi.org/10.1007/978-1-4612-0393-3_2}

\bibitem{BK3} Berchenko-Kogan, Y.: Bounds on the index of rotationally symmetric self-shrinking tori. Geom. Dedicata \textbf{213}, 83--106 (2021). \url{https://doi.org/10.1007/s10711-020-00569-9}

\bibitem{BK2} Berchenko-Kogan, Y.: Numerically computing the index of mean curvature flow self-shrinkers. Results Math. \textbf{77}, Paper No.~17 (2022). \url{https://doi.org/10.1007/s00025-021-01550-y}

\bibitem{CL} Coddington, E.~A., Levinson, N.: Theory of Ordinary Differential Equations. McGraw--Hill, New York (1955)

\bibitem{CM} Colding, T.~H., Minicozzi, W.~P., II: Generic mean curvature flow I: generic singularities. Ann. of Math. (2) \textbf{175}, 755--833 (2012). \url{https://doi.org/10.4007/annals.2012.175.2.7}

\bibitem{DK} Drugan, G., Kleene, S.~J.: Immersed self-shrinkers. Trans. Amer. Math. Soc. \textbf{369}, 7213--7250 (2017). \url{https://doi.org/10.1090/tran/6907}

\bibitem{DN} Drugan, G., Nguyen, X.~H.: Shrinking doughnuts via variational methods. J. Geom. Anal. \textbf{28}, 3725--3746 (2018). \url{https://doi.org/10.1007/s12220-017-9976-z}

\bibitem{Duan} Duan, X.: Uniqueness of the embedded self-shrinking torus of revolution in $\mathbb R^3$. Preprint (2026). \url{https://arxiv.org/abs/2612.01802v1}

\bibitem{GSC} Figueiredo, L.: Geometric and spectral classification of Angenent's tori. Preprint (2026). \url{https://arxiv.org/abs/2612.20840}

\bibitem{GSR} Figueiredo, L.: Geometric and spectral rigidity of rotational self-shrinking tori. Companion preprint (2026).

\bibitem{GT} Gilbarg, D., Trudinger, N.~S.: Elliptic Partial Differential Equations of Second Order. Springer, Berlin (2001). \url{https://doi.org/10.1007/978-3-642-61798-0}

\bibitem{Ka} Kato, T.: Perturbation Theory for Linear Operators. Springer, Berlin (1995). \url{https://doi.org/10.1007/978-3-642-66282-9}

\bibitem{KM} Kleene, S., M\o ller, N.~M.: Self-shrinkers with a rotational symmetry. Trans. Amer. Math. Soc. \textbf{366}, 3943--3963 (2014). \url{https://doi.org/10.1090/S0002-9947-2014-05721-8}. Numbering as in arXiv:1008.1609v2.

\bibitem{Liu} Liu, Z.~H.: The index of shrinkers of the mean curvature flow. Preprint (2016). \url{https://arxiv.org/abs/1603.06539v1}

\bibitem{MMM} Ma, J.~M.~S., Muhammad, A., M\o ller, N.~M.: Entropy bounds, compactness and finiteness theorems for embedded self-shrinkers with rotational symmetry. J. Reine Angew. Math. \textbf{793}, 239--259 (2022). \url{https://doi.org/10.1515/crelle-2022-0073}

\bibitem{Mramor} Mramor, A.: Compactness and finiteness theorems for rotationally symmetric self shrinkers. J. Geom. Anal. \textbf{31}, 5094--5107 (2021). \url{https://doi.org/10.1007/s12220-020-00470-7}

\bibitem{Palasek} Palasek, S.: A shrinking torus without rotational symmetry. Preprint (2026). \url{https://arxiv.org/abs/2611.41789v1}

\bibitem{Peng} Peng, P.: On the uniqueness of Angenent's torus among reflection-symmetric self-shrinkers of revolution. Preprint (2026). \url{https://arxiv.org/abs/2612.06287v1}

\bibitem{PengComp} Peng, P.: Comparison theorems for the profile curve equation of rotationally symmetric self-shrinkers. Preprint (2026). \url{https://arxiv.org/abs/2606.20276}

\bibitem{PW} Perdomo, O., Wei, G.: Kleene--M\o ller's conjecture on compact embedded rotational self-shrinker. Preprint (2026). \url{https://arxiv.org/abs/2612.03285v1}

\bibitem{Ze} Zettl, A.: Sturm--Liouville Theory. Math. Surveys Monogr. \textbf{121}. Amer. Math. Soc., Providence (2005). \url{https://doi.org/10.1090/surv/121}
\end{thebibliography}
\end{document}